\documentclass[11pt,a4paper]{amsart}
\usepackage[utf8]{inputenc}
\usepackage[T1]{fontenc}
\usepackage{lmodern}
\usepackage{amsmath,amssymb,amsthm,mathtools}
\usepackage[margin=2.7cm]{geometry}
\usepackage{enumitem}
\makeatletter
\providecommand*{\hyper@nopatch@thm}{}
\makeatother
\usepackage[hidelinks]{hyperref}

\newtheorem{theorem}{Theorem}[section]
\newtheorem{proposition}[theorem]{Proposition}
\newtheorem{lemma}[theorem]{Lemma}
\newtheorem{corollary}[theorem]{Corollary}
\theoremstyle{definition}

\theoremstyle{remark}
\newtheorem{remark}[theorem]{Remark}
\numberwithin{equation}{section}

\newcommand{\R}{\mathbb{R}}
\newcommand{\C}{\mathbb{C}}
\newcommand{\dd}{\,\mathrm{d}}
\newcommand{\1}{\mathbf{1}}
\newcommand{\X}{\mathcal{X}}
\newcommand{\Hc}{\mathcal{H}}
\newcommand{\Rc}{\mathcal{R}}
\newcommand{\Lc}{\mathcal{L}}
\newcommand{\Kc}{\mathcal{K}}
\newcommand{\Cc}{\mathcal{C}}
\newcommand{\inc}{\mathrm{inc}}
\newcommand{\sca}{\mathrm{sc}}
\DeclareMathOperator{\supp}{supp}
\DeclareMathOperator{\dist}{dist}
\DeclareMathOperator{\Ran}{Ran}

\begin{document}

\title[Point-source control: reachability and resonances]{Point-Source Control of Acoustic Waves with a Dispersive Inclusion: Reachability and Resonances}

\author{Ka\"{\i}s Ammari}
\address{LR Analysis and Control of PDEs, LR22ES03, Department of Mathematics, Faculty of Sciences of Monastir, University of Monastir, 5019 Monastir, Tunisia}
\email{kais.ammari@fsm.rnu.tn}

\author{Mourad Sini}
\address{Johann Radon Institute for Computational and Applied Mathematics (RICAM), Austrian Academy of Sciences, Altenbergerstrasse 69, A-4040 Linz, Austria}
\email{mourad.sini@oeaw.ac.at}

\date{}

\begin{abstract}
\noindent Let $\Omega\subset\R^3$ be a smooth bounded inclusion and let $z_1,\ldots,z_M\notin\overline\Omega$ be distinct source points. For $b,c_0,\tau>0$, we study the acoustic pressure $P$ and the internal oscillator field $u$ governed by
\[
\begin{aligned}
 c_0^{-2}P_{tt}-\Delta P+\frac b{\tau^2}\1_\Omega(P-u)
    &=\sum_{j=1}^M q_j(t)\delta_{z_j} &&\text{in }\R^3\times (0, +\infty),\\
 \tau^2u_{tt}+u&=P|_\Omega &&\text{in }\Omega \times (0, +\infty),
\end{aligned}
\]
with zero initial data and $q\in L^2(0,T)^M$, extended by zero after $T>0$. We study reachability, resonances and the persistence of pressure after the sources stop.
\begin{enumerate}[label=\textup{(\roman*)},leftmargin=2.4em,nosep]
\item \textbf{Reachability.} In the state space
\[
\X=L^2(\R^3)\times H^{-1}(\R^3)\times L^2(\Omega)^2,
\]
the terminal map $\Lc_Tq=(P,P_t,u,u_t)(T)$ is an isomorphism onto its closed range. The acoustic terminal map is a compact perturbation of the free acoustic map. It has closed range and a finite-dimensional kernel.

\item \textbf{Spectrum and resonances.} We characterize the spectrum of the coupled generator and investigate the scattering resonances created by the dispersive inclusion. For inclusions with connected exterior, infinitely many resonances accumulate at the
material frequencies $\pm i/\tau$, with asymptotic distribution
\[
 \lambda_m^+=\frac i\tau-\frac{ib}{2\tau^3}\nu_m+o(\nu_m),
 \qquad
 \nu_m\sim\left(\frac{|\Omega|}{6\pi^2m}\right)^{2/3},\qquad m\to\infty,
\]
where $\nu_m$ are the eigenvalues of the static Newtonian potential operator.

\item \textbf{Persistence of the pressure after excitation.} In the absence of the inclusion, the pressure vanishes in any bounded observation region after a finite propagation time by Huygens' principle. The dispersive inclusion supports resonant contributions with arbitrarily large characteristic lifetimes
$(-\operatorname{Re}\lambda_m)^{-1}$. We characterize their excitation through point-source controls and quantify the associated control costs.
For a spherical inclusion and a single exterior point source, we prove that every nonzero finite-duration excitation produces an interior pressure that neither vanishes eventually nor satisfies any exponential decay bound. For an accessible simple pole, we can choose the duration and amplitudes of the sources so that, once the sources have stopped and the incident field has vanished throughout the inclusion, the total interior pressure approximates the corresponding mode over its lifetime.
\end{enumerate}

\end{abstract}


\maketitle
\vspace{0pt plus 1\baselineskip}

\section{Introduction}

\subsection{The model}
\noindent Let $\Omega\subset\R^3$ be a bounded open set with smooth boundary, and let $c_0>0$, $\tau>0$, $b>0$
and $T>0$ be given. Set $b(x)=b\,\1_\Omega(x)$. Let $z_1,\dots,z_M\in\R^3\setminus\overline\Omega$ be
pairwise distinct points. For $q=(q_1,\dots,q_M)\in L^2(0,T)^M$,
extended by zero outside $(0,T)$, we consider the causal problem for all
$t>0$:
\begin{equation}\label{eq:main}
\left\{
\begin{aligned}
&c_0^{-2}\partial_t^2 P-\Delta P+\frac{b(x)}{\tau^2}P
-\frac{b(x)}{\tau^2}\int_0^t\frac1\tau\sin\Big(\frac{t-s}{\tau}\Big)P(x,s)\dd s
=\sum_{j=1}^Mq_j(t)\,\delta_{z_j}
\quad\text{in }\R^3\times(0,\infty),\\
&P(\cdot,0)=\partial_tP(\cdot,0)=0\quad\text{in }\R^3 .
\end{aligned}\right.
\end{equation}

\noindent We study the states prescribed at a fixed time $T$ and the pressure they generate after the exterior sources stop. In the homogeneous three-dimensional medium, the retarded pressure vanishes in each bounded observation region once the last emitted waves have passed. A dispersive
inclusion retains internal oscillator excitation and supports resonant contributions with much longer characteristic lifetimes. Motivated by using dense bubble clusters to prolong acoustic activity in sonotherapy, we characterize the reachable full states and quantify their excitation of these contributions. Thus terminal reachability and subsequent local pressure evolution are complementary questions and the latter depends on all four acoustic and oscillator components at time $T$.

\noindent The model (\ref{eq:main}) is the effective volume model of Mukherjee and Sini \cite{MS24a}, where $\Omega$ is the region occupied by the cluster of bubbles, $1/\tau$ is their common Minnaert frequency, and $b$ measures their collective coupling to the acoustic field. A distribution along a surface instead gives an effective transmission condition \cite{MS24b}. For a single bubble, the Minnaert frequency and the monopole approximation were justified by H. Ammari et al. in \cite{AFGLZ18}, generalizing, to arbitrary shapes, the original spherical and formal calculations by Minnaert \cite{Min33}. The time-dependent field, including large time behavior, generated by a single resonator is studied by Li and Sini in \cite{LS24}. We take the model (\ref{eq:main}) as our starting point. Unless otherwise specified, the geometry and material parameters are fixed.

\subsection{The oscillator and the frequency-dependent contrast}
\noindent The sinusoidal kernel is the impulse response of the undamped oscillator $\tau^2\partial_t^2+1$. Define
\begin{equation}\label{eq:defu}
u(x,t)=\int_0^t\tau^{-1}\sin((t-s)/\tau)P(x,s)\dd s,\qquad x\in\Omega .
\end{equation}
Then $\tau^2u_{tt}+u=P|_\Omega$ with zero initial data. The four components $(P,P_t,u,u_t)$ thus give a local state for \eqref{eq:main}. The conservative coupling and its energy are given in Subsection~\ref{sec:reformulation}. For time-harmonic fields of the form $e^{-i\omega t}p(x)$, the squared refractive index is
\begin{equation}\label{eq:index}
n(x,\omega)^2=1+\frac{c_0^2 b\,\1_\Omega(x)}{1-\tau^2\omega^2}.
\end{equation}
As $\omega$ approaches $1/\tau$ from below, the interior wave number tends to infinity while the exterior wave number tends to $1/(c_0\tau)$. Thus interior fields with increasingly large wave numbers can radiate at nearly the same exterior frequency. Theorems~\ref{thm:introbody} and~\ref{thm:width} characterize these scattering resonances and quantify their frequencies and damping.

\subsection{Main results}
\noindent Let
\[
\X=L^2(\R^3)\times H^{-1}(\R^3)\times L^2(\Omega)\times L^2(\Omega),
\qquad \X^P=L^2(\R^3)\times H^{-1}(\R^3),
\]
and $\Pi:\X\to\X^P$ be the projection onto the first two components. By Theorem~\ref{thm:wp},
\eqref{eq:main} is well posed for $q\in L^2(0,T)^M$, with a state in $C([0,T];\X)$. The
\emph{control-to-state map} is
\[
\Lc_T:L^2(0,T)^M\to\X,\qquad \Lc_Tq=\big(P(T),\partial_tP(T),u(T),\partial_tu(T)\big).
\]
We set $\Lc_T^P=\Pi\Lc_T$ and define the \emph{reachable sets}
\[
\Rc_T=\Lc_T\big(L^2(0,T)^M\big)\subset\X,\qquad \Rc_T^P=\Pi\Rc_T\subset\X^P .
\]
Throughout, $q_j\in L^2(0,T)$ denotes a source history in the time variable $t$. At time $T$ its
radial profile is $f_j(r)=q_j(T-r/c_0)$ for $0<r<c_0T$ and zero for $r>c_0T$.
Thus $r=c_0(T-t)$ gives
$\|f_j\|_{L^2(0,c_0T)}^2=c_0\|q_j\|_{L^2(0,T)}^2$.
For any such radial profile $f$, the outgoing spherical wave centred at $z_j$ is

\begin{equation}\label{eq:outgoing}
\Theta_j[f]=\Big(\frac{f(r_j)}{4\pi r_j},\ -c_0\,\frac{1}{r_j}\partial_{r_j}\Big(r_j\frac{f(r_j)}{4\pi r_j}\Big)\Big)\in\X^P,
\qquad r_j=|x-z_j| .
\end{equation}
For smooth controls the radial derivative satisfies
$f_j'(r)=-c_0^{-1}q_j'(T-r/c_0)$ on $(0,c_0T)$.
For $L^2$ controls, Lemma~\ref{lem:inc} interprets the velocity in $H^{-1}(\R^3)$.

\begin{theorem}[Reachable sets]\label{thm:main}
\noindent Let $T>0$. Then:
\begin{enumerate}[label=\textup{(\roman*)},leftmargin=2.2em]
\item $\Lc_T$ is injective and $\Rc_T$ is a closed subspace of $\X$. Hence $\Lc_T$ is an isomorphism from
$L^2(0,T)^M$ onto $\Rc_T$. In particular, every reachable state is produced by a unique control, and the
control depends continuously on the state.
\item $\Rc_T^P$ is closed in $\X^P$ and $\ker\Lc_T^P$ is finite-dimensional.
\item \textup{(Acoustic part.)} For every $q\in L^2(0,T)^M$,
\[
\Lc_T^Pq=\sum_{j=1}^M\Theta_j\big[q_j(T-\cdot/c_0)\big]+\Kc_Tq,
\]
where $\Kc_T:L^2(0,T)^M\to H^1(\R^3)\times L^2(\R^3)$ is bounded, with values supported in
$\{x:\dist(x,\Omega)\le c_0T\}$. Consequently, the acoustic reachable set consists of superpositions of
outgoing spherical waves centred at the sources, corrected by a compactly supported finite-energy field:
\[
\Rc_T^P=S_T\big(\Rc_T^0\big),\qquad
\Rc_T^0:=\Big\{\sum_{j=1}^M\Theta_j\big[q_j(T-\cdot/c_0)\big]:\ q\in L^2(0,T)^M\Big\},
\]
where $S_T-I$ is a compact operator on $\X^P$. Here $\Rc_T^0$ is the reachable set in the absence of the inclusion (i.e. $b=0$), see \cite{ASfree}.
\item \textup{(Resonator part.)} The map $\Cc_Tq=(u(T),\partial_tu(T))$ is bounded from $L^2(0,T)^M$ into
$H^1(\Omega)^2$. Every reachable state has its resonator part in $H^1(\Omega)^2$. Given the acoustic part of a
reachable state, its resonator part is determined up to the finite-dimensional space
$\Cc_T(\ker\Lc_T^P)$. In particular, $\Rc_T$ has infinite codimension in $\Rc^P_T\times L^2(\Omega)^2$.
\end{enumerate}
\end{theorem}

\begin{theorem}[Point observation on the reachable quotient]\label{thm:introdual}
\noindent Let $\Hc=H^1(\R^3)\times L^2(\R^3)\times L^2(\Omega)^2$, and let $\Gamma_T$ take terminal data of the adjoint system to their $M$ acoustic point traces on $(0,T)$, defined by transposition. Then for every $T>0$, $\Gamma_T$ maps $\Hc$ onto $L^2(0,T)^M$ and
\[
 \operatorname{dist}_{\Hc}(\Psi,\ker\Gamma_T)
 \le C_T\|\Gamma_T\Psi\|_{L^2(0,T)^M},\qquad \Psi\in\Hc .
\]
\end{theorem}
\noindent The estimate gives stable recovery of the observable part of the adjoint data.
An error of size $\varepsilon$ in the point traces changes the unique minimum-norm
representative in $(\ker\Gamma_T)^\perp$ by at most $C_T\varepsilon$ in $\Hc$.
The pairing, the interpretation of the traces, and the corresponding criterion for membership in $\Rc_T$ are given in Subsection~\ref{sec:dual}.

\subsection{The spectrum and resonances}
\noindent We use the Laplace variable $\lambda$. An outgoing pole
$\lambda=x+iy$, with $x<0$, has damping $-x$ and oscillation frequency $|y|$. Set
\[
 a(\lambda)=\frac{b\lambda^2}{1+\tau^2\lambda^2},\qquad
 F(\lambda)=I+a(\lambda)N_\lambda,
\]
where $N_\lambda$ is the volume potential on $L^2(\Omega)$ with kernel $e^{-\lambda|x-y|/c_0}/(4\pi|x-y|)$. The scattering resonances are the poles of $F(\lambda)^{-1}$ and their multiplicities are the algebraic characteristic multiplicities of $F$. Their relation to the spectrum is as follows.

\begin{theorem}[Spectrum and continuation]\label{thm:introspec}
\noindent The homogeneous generator is skew-adjoint in the energy space $\Hc_E$, see Section~\ref{sec:spectral}. Its spectrum and essential spectrum equal $i\R$, and its point spectrum is empty. The volume resolvent extends meromorphically to $\C\setminus\{\pm i/\tau\}$ and is holomorphic on
$\{\operatorname{Re}\lambda\ge0\}\setminus\{\pm i/\tau\}$.
\end{theorem}

\noindent The material frequencies $\pm i/\tau$ are excluded from the Fredholm domain. Infinitely many outgoing poles accumulate there. Their leading distribution is determined by the static Newtonian operator $N_0$.

\begin{theorem}[Resonances at the material frequencies]\label{thm:introbody}
\noindent Assume that $\R^3\setminus\overline\Omega$ is connected. Let
$\nu_1\ge\nu_2\ge\cdots>0$ be the eigenvalues of $N_0$, repeated according to multiplicity. For fixed $b,c_0,\tau>0$, the poles in sufficiently small punctured neighborhoods of $\pm i/\tau$ can be enumerated in conjugate families $\lambda_m^-=\overline{\lambda_m^+}$, with algebraic multiplicities, so that
\[
 \lambda_m^+=\frac i\tau-\frac{ib}{2\tau^3}\nu_m+o(\nu_m),
 \qquad
 \nu_m\sim\left(\frac{|\Omega|}{6\pi^2m}\right)^{2/3},
 \qquad m\to\infty.
\]
In particular,
$1/\tau-\operatorname{Im}\lambda_m^+\sim b\nu_m/(2\tau^3)$ and
$0<-\operatorname{Re}\lambda_m^+=o(\nu_m)$. The leading term of the damping depends on the radiation of the normalized
interior field, as given by \eqref{eq:width}. For $\Omega=B_R$, the radial poles
near $i/\tau$ satisfy
\[
 \operatorname{Re}\lambda_n^{\rm rad}
 =-\frac{b}{c_0R\tau^4}\big(\nu_n^{\rm rad}\big)^2
    +O\big((\nu_n^{\rm rad})^3\big),\qquad
 \nu_n^{\rm rad}=\frac{R^2}{(n+\tfrac12)^2\pi^2},\qquad n\to\infty .
\]
Here $n$ counts radial modes only. The coefficient changes with the spherical
harmonic degree, as shown in Proposition~\ref{prop:radial}.
\end{theorem}

\noindent The indexing in this theorem compares spectra ordered with multiplicities. It gives neither simplicity of the poles nor a correspondence between individual Newtonian eigenfunctions and resonant fields. For an isolated spectral region, a contour count of one implies algebraic simplicity; see Proposition~\ref{prop:GS-count}.

\noindent In the distinct regime where the mode is fixed and $b\ll 1$, Theorem~\ref{thm:smallcoupling} gives resonance clusters determined by the eigenvalues of $N_{i/\tau}$.
Corollary~\ref{cor:frozen-spectrum} relates the eigenvalue distribution of $N_{i/\tau}$ to that of $N_0$. For a ball, Proposition~\ref{prop:radial-large} also gives poles whose oscillation frequencies tend to infinity. A full description of the poles away from the material frequencies will be addressed in a forthcoming work.

\subsection{Pressure after the sources stop}\label{sec:introcontrol}
\noindent The unforced evolution starts from the generally nonzero state
$Z_T=\Lc_Tq$ at $t=T$. In the absence of the dispersive inclusion ($b=0$), the three-dimensional
Huygens principle implies that the pressure vanishes in any bounded observation region
after a finite time following the cessation of the excitation; see
Subsection~\ref{sec:free-persistence}. In contrast, for $b>0$ and a connected exterior,
Theorem~\ref{thm:introbody} gives resonances with
$0<-\operatorname{Re}\lambda_m^+=o(\nu_m)$. Their characteristic lifetimes
$(-\operatorname{Re}\lambda_m^+)^{-1}$ therefore tend to infinity.
Section~\ref{sec:rescontrol} studies how these resonances can be excited by exterior
point sources and how they affect the subsequent pressure. For a simple pole $\lambda_p$ and a normalized interior mode $\phi_p$, Proposition~\ref{prop:cb-residue} identifies the residue of the continued future pressure as $\phi_pr_p(q)$, where
\begin{equation}\label{eq:intro-residue-moment}
 r_p(q)=\sum_{j=1}^M\kappa_{pj}
                \int_0^T e^{\lambda_p(T-t)}q_j(t)\dd t.
\end{equation}
This is a bounded functional of the full reachable terminal state. The coupling $\kappa_{pj}$ is proportional to the outgoing mode at $z_j$, by \eqref{eq:cb-reciprocity}; a pole is accessible when $\kappa_p:=(\kappa_{pj})^M_{j=1}\ne0$. Its contour-defined pressure contribution is $r_p(q)\phi_pe^{\lambda_ps}$ and has amplitude lifetime $(-\operatorname{Re}\lambda_p)^{-1}$.

\noindent Theorem~\ref{thm:cb-finite} prescribes any finite collection of distinct accessible simple amplitudes, with minimum squared control norm $r^*G_T^{-1}r$. For a ball, Proposition~\ref{prop:cb-radial-coupling} gives $\|\kappa_n\|\asymp n^{-4}$, the same order as the radial
widths. In particular, the radial lifetime
$\mathcal T_n=(-\operatorname{Re}\lambda_n^{\rm rad})^{-1}\asymp n^4$ grows
at the same rate as the minimum norm of a complex control prescribing a unit radial
pressure residue at fixed $T$, with no constraints on the other residues.
Thus longer lifetimes come with weaker source coupling and a greater excitation cost. Theorem~\ref{thm:cb-radial-sharp} gives the sharp worst-case cost $n^{4+3J}$ for prescribing $J+1$ consecutive radial pressure residues.

\noindent Theorem~\ref{thm:cb-persistence} relates a residue to the total pressure. Excitation of a simple pole of width $\gamma_p$ excludes an eventual
exponential bound at any rate greater than $\gamma_p$. In a ball, every
nonzero single-source history excites radial poles of arbitrarily small
width. Hence the interior pressure is nonzero at arbitrarily late times
and satisfies no exponential decay bound of any positive rate.

{
\noindent Can we generate a given mode $\phi_p$ in $\Omega$ and follow its evolution
after the sources stop? For an accessible simple pole $\lambda_p$,
Theorem~\ref{thm:cb-preparation} shows that we can choose $T$ and $q$ so that
$P(T+s)|_\Omega$ is arbitrarily close to $e^{\lambda_p s}\phi_p$ in $L^2(\Omega)$,
uniformly for $0\le s\le1/\gamma_p$. By time $T$ all the direct waves have left $\Omega$.
\par}

\noindent Since the dispersive model \eqref{eq:main} arises from a suitably
distributed cluster of bubbles \cite{MS24a}, its effective material parameters can,
in principle, be adjusted through the properties of the cluster. This motivates the
design of dispersive inclusions supporting resonances with small radiative widths
$-\operatorname{Re}\lambda_p$ and sufficiently strong coupling to exterior sources,
in order to prolong the acoustic response after the excitation ceases.

\subsection{Relation to previous works}
\noindent For distributed and concentrated control of waves, the dual relation between source synthesis and observation is developed in \cite{Lio88b,Lio88a,TW09}. Pointwise observation and the associated moment problems occur in the work of Haraux and Jaffard \cite{HJ91} and Avdonin and Ivanov \cite{AI95}. The connection between observability and stabilization by unbounded feedback has been investigated by Ammari and Tucsnak~\cite{AT01} and further developed by Ammari and Nicaise~\cite{AN15}. The influence of the actuator location on the pointwise stabilization of a vibrating string was studied by Ammari, Henrot and Tucsnak~\cite{AHT01}. Recently, in the homogeneous three-dimensional problem, Ammari and Sini \cite{ASfree} characterize the finite-energy terminal range for $H_0^1(0,T)^M$ sources and reconstruct the amplitudes from radiation data. In the current work, the terminal map allows $L^2$ amplitudes. The outgoing pressure can have a $1/|x-z_j|$ singularity at a source, while the field radiated by the inclusion has finite energy. This difference in regularity makes the acoustic correction compact in $\X^P$. This compactness gives closed range and a finite-dimensional kernel. Injectivity of the full terminal map follows by time translation of a control with zero terminal state.

\noindent In related work with a different objective, Mukherjee and Sini \cite{MStracking} study finite-dimensional trajectory tracking using resonant bubbles as effective point actuators. It is worth emphasizing that here the medium is an extended dispersive inclusion, and we study terminal reachability and the subsequent pressure response.  We consider the evolution of a prescribed mode after the sources stop. The more general problem of tracking space-time pressure trajectories remains open.

\noindent Let us now return to the resonance analysis. For a high-contrast transmission resonator, Li and Sini \cite{LSFP} use the exterior Dirichlet-to-Neumann map and Gohberg--Sigal theory to locate poles near fixed interior Neumann frequencies. A fixed contour is chosen around a reference eigenspace, and small contrast preserves
the total algebraic multiplicity inside it. There, the contrast threshold depends on the chosen frequency window. In the present problem, the Dirichlet-to-Neumann map also gives an exact reduction, while the material frequencies are accumulation points outside the Fredholm domain. At fixed material parameters the required limit is the
Newtonian index $m\to\infty$.

\noindent Gohberg--Sigal theory \cite{GS71} provides local multiplicity counts and the fixed-mode expansion as $b\ll 1$. For the infinite cluster, the static transmission form has inverse $N_0$, and the comparison theorem of Markus and Matsaev \cite{MM85} gives the distribution of
the full outgoing pencil without requiring separation of individual Newtonian eigenvalues. Gohberg--Sigal theory also applies to clusters enclosed by a fixed contour. The difficulty here is to control the comparison on a sequence of contours isolating individual Newtonian eigenvalues as $m\to\infty$. The two methods thus play complementary roles. The imaginary part of the volume potential then yields the radiative widths. These spectral results enter the control problem through the exact residue moments
\eqref{eq:intro-residue-moment}.
\bigskip

\noindent The rest of the paper is organized as follows.
Section~\ref{sec:reachability} begins with the local reformulation and its energy, then establishes well-posedness, reachability and the dual point-observation statements. Section~\ref{sec:spectral} studies the
outgoing poles and their accumulation at the material frequencies $\pm\frac{i}{\tau}$. Section~\ref{sec:rescontrol} relates reachable terminal states to the excitation, characteristic lifetime and persistence of the resonant pressure. Section~\ref{sec:nondispersive-comparison} compares these results with the non-dispersive model and proves the approximation result for a given mode.

\section{Well-posedness, reachability and duality}\label{sec:reachability}

\subsection{Local reformulation and energy}\label{sec:reformulation}

\noindent Let $\beta:=b/\tau^2$. With $u$ defined by \eqref{eq:defu}, we have $u(\cdot,0)=\partial_tu(\cdot,0)=0$
and $\tau^2\partial_t^2u+u=P$ in $\Omega$. Conversely, the solution of this Cauchy problem is given by
\eqref{eq:defu}. Hence \eqref{eq:main} is equivalent to
\begin{equation}\label{eq:aug}
\left\{
\begin{aligned}
&c_0^{-2}\partial_t^2P-\Delta P+\beta\,\1_\Omega(P-u)=\sum_{j=1}^Mq_j(t)\delta_{z_j}&&\text{in }\R^3\times(0,\infty),\\
&\tau^2\partial_t^2u+u-P=0&&\text{in }\Omega\times(0,\infty),\\
&(P,\partial_tP)(0)=0,\quad(u,\partial_tu)(0)=0 .
\end{aligned}\right.
\end{equation}
Writing $Z=(P,u)$, the system has the symmetric form $\mathcal MZ''+\mathcal AZ=F$ with
\begin{equation}\label{eq:sym}
\mathcal M=\begin{pmatrix}c_0^{-2}&0\\0&b\,\1_\Omega\end{pmatrix},\quad
\mathcal A=\begin{pmatrix}-\Delta+\beta\1_\Omega&-\beta\1_\Omega\\-\beta\1_\Omega&\beta\1_\Omega\end{pmatrix},\quad
F=\begin{pmatrix}\sum_jq_j\delta_{z_j}\\0\end{pmatrix},
\end{equation}
where the second equation has been multiplied by $\beta$ (note that $\beta\tau^2=b$). The operator
$\mathcal A$, on its graph domain, is symmetric and nonnegative. Also, for smooth finite-energy solutions of the unforced coupled equations ($F=0$), with generally nonzero Cauchy data, the energy
\begin{equation}\label{eq:energy}
E(t):=\frac12\int_{\R^3}\big(c_0^{-2}|\partial_tP|^2+|\nabla P|^2\big)\dd x
+\frac12\int_\Omega\big(\beta|P-u|^2+b|\partial_tu|^2\big)\dd x
\end{equation}
is conserved. To see why the difference $P-u$ occurs, test the wave equation by
$P_t$ and the oscillator equation $bu_{tt}+\beta(u-P)=0$ by $u_t$.
The two coupling terms sum to
\[
 \beta\int_\Omega\big[(P-u)P_t+(u-P)u_t\big]\dd x
 =\frac{\beta}{2}\frac{\mathrm d}{\mathrm dt}\int_\Omega|P-u|^2\dd x .
\]
Thus the coupling stores energy only where the pressure and the oscillator
displacement differ. Integrating the Laplacian by parts gives the gradient
term in \eqref{eq:energy}, and the two acceleration terms give the kinetic
energies. Their sum with the coupling term yields $E'(t)=0$.

\subsection{Well-posedness and the natural state space}\label{sec:wp}
\noindent We first separate the explicit field generated by the point sources. The remaining coupled system has volume sources and can be solved in the energy space. This decomposition allows us to admit $L^2$ controls without imposing finite energy on the incident field.

\subsubsection{The incident field}
\noindent Extend each $q_j$ by zero to $\R\setminus(0,T)$ and set
\begin{equation}\label{eq:inc}
P_\inc(x,t)=\sum_{j=1}^M\frac{q_j(t-|x-z_j|/c_0)}{4\pi|x-z_j|} .
\end{equation}
By Kirchhoff's formula and density, $P_\inc$ solves
$c_0^{-2}\partial_t^2P_\inc-\Delta P_\inc=\sum_jq_j\delta_{z_j}$ in $\mathcal D'(\R^3\times(0,\infty))$ with zero
initial data.

\begin{lemma}\label{lem:inc}
\noindent For $q\in L^2(0,T)^M$ we have $P_\inc\in C([0,T];L^2(\R^3))\cap C^1([0,T];H^{-1}(\R^3))$ and
\[
\sup_{0\le t\le T}\Big(\|P_\inc(t)\|_{L^2}+\|\partial_tP_\inc(t)\|_{H^{-1}}\Big)\le C\|q\|_{L^2(0,T)^M}.
\]
Moreover, for a single source and $t\le T$,
\begin{equation}\label{eq:isometry}
\Big\|\frac{q_j(t-|\cdot-z_j|/c_0)}{4\pi|\cdot-z_j|}\Big\|_{L^2(\R^3)}^2=\frac{c_0}{4\pi}\|q_j\|^2_{L^2(0,t)} .
\end{equation}
\end{lemma}

\begin{proof}
\noindent Polar coordinates about $z_j$ give
$\int_0^\infty\frac{|q_j(t-r/c_0)|^2}{16\pi^2r^2}4\pi r^2\dd r=\frac{c_0}{4\pi}\int_0^t|q_j(s)|^2\dd s$, which is
\eqref{eq:isometry}. The continuity in $L^2$ follows from the continuity of translations in $L^2(\R)$.

\noindent For the time derivative, take $q_j\in C_c^\infty(0,T)$ and write $g=F(r)/(4\pi r)$ with $F(r)=q_j(t-r/c_0)$ and $r=|x-z_j|$.
Since $\partial_tF=-c_0\partial_rF$, we have $\partial_tg=-c_0(\partial_rg+g/r)$. For $\phi\in C_c^\infty(\R^3)$,
an integration by parts (the boundary term on $\{r=\varepsilon\}$ is $O(\varepsilon)$) and
$\operatorname{div}((x-z_j)/r)=2/r$ give
\[
\langle\partial_tg,\phi\rangle=c_0\int_{\R^3}g\Big(\partial_r\phi+\frac{\phi}{r}\Big)\dd x .
\]
By Hardy's inequality $\|\phi/r\|_{L^2}\le2\|\nabla\phi\|_{L^2}$, we get
$|\langle\partial_tg,\phi\rangle|\le3c_0\|g\|_{L^2}\|\nabla\phi\|_{L^2}$. Together with \eqref{eq:isometry} this gives
$\|\partial_tg(t)\|_{H^{-1}}\le C\|q_j\|_{L^2(0,T)}$. For fixed $z_j$ the right-hand side of the pairing defines
a bounded operator $L^2\to H^{-1}$ applied to $g(t)$. Since $g$ is continuous in $L^2$,
its derivative is continuous in $H^{-1}$. Approximating $q_j$ in $L^2(0,T)$
by test functions, the two uniform estimates give convergence of the fields
in $C([0,T];L^2)$ and of their derivatives in $C([0,T];H^{-1})$.
Passing to the limit in the time integral of the derivative proves the claim.
\end{proof}

\begin{remark}[The choice of $\X$]\label{rem:whyX}
\noindent We allow every $q\in L^2(0,T)^M$. Extending $q$ by zero is a
convention for evaluating \eqref{eq:inc} and imposes no endpoint traces.
For example, one source with $q_1=1$ on $(0,T)$ gives
$P_\inc(T)=\1_{\{r_1<c_0T\}}/(4\pi r_1)$, which belongs to $L^2(\R^3)$
and has infinite energy. If we additionally require finite acoustic energy
at the single time $T$, the admissible histories are exactly
$q\in H_0^1(0,T)^M$ (see Subsection~\ref{sec:vanishing}).
Even then a source with $q_j(t)\ne0$ can produce a $1/r_j$ singularity
at an intermediate time $t$. For the full class of $L^2$ controls we therefore use $\X$, one acoustic
derivative below the inhomogeneous energy space
\[
\Hc=H^1(\R^3)\times L^2(\R^3)\times L^2(\Omega)\times L^2(\Omega).
\]
The homogeneous energy space $\Hc_E$, defined in
Section~\ref{sec:spectral}, uses $\dot H^1$ in its first component.
The energy \eqref{eq:energy} need not be finite on $\X$.
\end{remark}

\subsubsection{The coupled system}
\noindent Let $\mathbb A_0$ be the generator of the free wave group on $\X^P$ and on $H^1\times L^2$, acting as
$(P,P')\mapsto(P',c_0^2\Delta P)$. On $\X$ and on $\Hc$ we consider
\[
\mathbb A=\mathbb A_0\oplus\begin{pmatrix}0&1\\0&0\end{pmatrix}+\mathbb B,\qquad
\mathbb B(P,P',u,u')=\Big(0,\,-c_0^2\beta\1_\Omega(P-u),\,0,\,\tau^{-2}(P|_\Omega-u)\Big).
\]
The operator $\mathbb B$ is bounded on $\X$ and on $\Hc$. By the bounded perturbation theorem
\cite[Thm.~3.1.1]{Paz83}, $\mathbb A$ generates a $C_0$-group on both spaces.

\begin{theorem}[Well-posedness]\label{thm:wp}
\noindent For every $q\in L^2(0,T)^M$, problem \eqref{eq:aug} (equivalently \eqref{eq:main}) has a unique solution with
\[
P\in C([0,T];L^2(\R^3))\cap C^1([0,T];H^{-1}(\R^3)),\qquad u\in C^2([0,T];L^2(\Omega)),
\]
in the sense of distributions, and $\|(P,\partial_tP,u,\partial_tu)\|_{C([0,T];\X)}\le C\|q\|_{L^2(0,T)^M}$. Moreover
$P=P_\inc+P_\sca$, where
\[
(P_\sca,\partial_tP_\sca,u,\partial_tu)\in C([0,T];\Hc),\qquad
\supp P_\sca(\cdot,t)\subset\{x:\dist(x,\Omega)\le c_0t\}.
\]
\end{theorem}

\begin{proof}
\noindent Write $P=P_\inc+W$. Then $(W,u)$ must solve
\begin{equation}\label{eq:W}
\left\{
\begin{aligned}
&c_0^{-2}\partial_t^2W-\Delta W+\beta\1_\Omega(W-u)=-\beta\1_\Omega P_\inc,\\
&\tau^2\partial_t^2u+u-W=P_\inc|_\Omega,\qquad (W,\partial_tW,u,\partial_tu)(0)=0 .
\end{aligned}\right.
\end{equation}
By Lemma~\ref{lem:inc}, the source terms belong to $C([0,T];L^2)$, with norm at most $C\|q\|$. The
variation of constants formula for the group generated by $\mathbb A$ on $\Hc$ gives a unique mild
solution in $C([0,T];\Hc)$, which is a distributional solution. Write $V$ for
its second component. The first equation of the first-order system gives
$\partial_tW=V$ in distributions. Since $V\in C([0,T];L^2(\R^3))$ and
$W(0)=0$, we have $W(t)=\int_0^t V(s)\dd s$ in $L^2(\R^3)$. Hence
$W\in C^1([0,T];L^2(\R^3))$. By the embedding $L^2\hookrightarrow H^{-1}$
and Lemma~\ref{lem:inc}, $P=P_\inc+W$ belongs to $C^1([0,T];H^{-1}(\R^3))$,
with $\partial_tP=\partial_tP_\inc+V$. The equation
$u_{tt}=\tau^{-2}(P|_\Omega-u)$ now gives $u\in C^2([0,T];L^2(\Omega))$.
The support property follows from finite speed of propagation for the free
wave operator as $W$ solves $c_0^{-2}\partial_t^2W-\Delta W=G$, with $G=-\beta\1_\Omega(P_\inc+W-u)$ supported in
$\overline\Omega\times[0,T]$.

\noindent For uniqueness, the difference of two solutions solves the homogeneous system with zero data. It is a
weak solution in $C([0,T];\X)$ of the abstract Cauchy problem for $\mathbb A$, and therefore vanishes by
Ball's characterization of weak solutions \cite{Bal77}.
\end{proof}

\noindent We set $P_\sca=W$. The map $\Lc_T$ of the introduction is thus well defined, linear and bounded from
$L^2(0,T)^M$ to $\X$. By time invariance and zero initial data, delaying a control shows that
$\Rc_T\subset\Rc_{T'}$ for $T\le T'$.

\noindent Extending $q$ by zero gives a unique global solution, by the same
construction on each finite time interval and uniqueness. For the full state
$Z(t)=(P,P_t,u,u_t)(t)$, the continuation after the controls stop is
\begin{equation}\label{eq:global-continuation}
 Z(T+s)=e^{s\mathbb A}\Lc_Tq,\qquad s\ge0,
\end{equation}
in $\X$. Although \eqref{eq:aug} is unforced after $T$, the incident field on
$\Omega$ may still be nonzero because of the travel time. Thus
\eqref{eq:W} may remain forced. For the growth estimate needed in the
Laplace transform, see Proposition~\ref{prop:group-growth}.

\subsection{The free case}\label{sec:free}
\noindent Let $P^0$ denote the pressure generated by the given sources
when $b=0$. It solves the same free wave equation with the same zero initial
data as $P_\inc$ in \eqref{eq:inc}. Uniqueness gives $P^0=P_\inc$.
The free acoustic terminal map is
\[
 \Lc_T^0q:=(P^0(T),\partial_tP^0(T))
  =(P_\inc(T),\partial_tP_\inc(T))
  =\sum_{j=1}^M\Theta_j[f_j]\in\X^P .
\]
Here $f_j(r)=q_j(T-r/c_0)$ with the zero extension used in \eqref{eq:inc}.
For $b>0$, $P_\inc$ is the incident part of the total pressure, and
$\Lc_T^Pq=\Lc_T^0q+(P_\sca(T),\partial_tP_\sca(T))$.
Every profile $f_j\in L^2(0,c_0T)$ occurs, since the inverse change of variables
is $q_j(t)=f_j(c_0(T-t))$.

\begin{proposition}\label{prop:free}
\noindent The map $\Lc_T^0:L^2(0,T)^M\to\X^P$ is bounded below: there is $\gamma>0$ with
$\|\Lc_T^0q\|_{\X^P}\ge\gamma\|q\|$ for all $q$. In particular $\Rc^0_T$ is closed and $\Lc^0_T$ is an
isomorphism onto it.
\end{proposition}

\noindent For controls in $H_0^1(0,T)^M$, the finite-energy analogues of Proposition~\ref{prop:free} and the compact Gram decomposition below were proved in \cite[Theorem~4.3 and Proposition~4.4]{ASfree}; the unique-continuation argument also appears in \cite[Lemma~3.4]{ASfree}. Here, we need the corresponding results for $L^2(0,T)^M$ controls and
the state space $L^2(\R^3)\times H^{-1}(\R^3)$. We first establish the Gram identity for the pressure alone.

\begin{lemma}\label{lem:gram}
\noindent The terminal pressure map $A=\Pi_1\Lc_T^0:L^2(0,T)^M\to L^2(\R^3)$ is given by
\[
 Aq(x)=\sum_{j=1}^M g_j(x),\qquad
 g_j(x)=\frac{q_j(T-r_j/c_0)}{4\pi r_j},\qquad r_j=|x-z_j|,
\]
where each $q_j$ is extended by zero. Its Gram operator satisfies
$A^*A=(c_0/4\pi)I+\Kc$, with $\Kc$ self-adjoint and Hilbert--Schmidt on
$L^2(0,T)^M$. In particular, $\ker A$ is finite-dimensional and $A$ is
bounded below on $(\ker A)^\perp$.
\end{lemma}
\begin{proof}
\noindent The diagonal terms in $\|Aq\|^2$ follow from \eqref{eq:isometry} at $t=T$.
For $i\ne j$ set $d=|z_i-z_j|$, $\rho=r_i$ and $\sigma=r_j$.
Integration in the azimuthal angle about the line of centres gives
$2\pi\rho\sigma\,\dd\rho\dd\sigma/d$ on $|\rho-\sigma|<d<\rho+\sigma$.
Substituting $\rho=c_0(T-t)$ and $\sigma=c_0(T-s)$ yields
\[
 (g_i,g_j)_{L^2(\R^3)}
 =\frac{c_0^2}{8\pi d}\int_0^T\!\int_0^T
 \1_{\{c_0|t-s|<d<c_0(2T-t-s)\}}\,
 q_i(t)\overline{q_j(s)}\dd s\dd t .
\]
Each off-diagonal kernel is bounded on $(0,T)^2$, hence square-integrable. Summation and polarization give the asserted Gram operator.

\noindent For every $q$, $(A^*Aq,q)=\|Aq\|^2$, hence
$\ker A=\ker A^*A=\ker(\Kc+(c_0/4\pi)I)$. The nonzero spectral values of the compact self-adjoint operator $\Kc$ are isolated eigenvalues of finite multiplicity and can accumulate only at zero. It follows that
$\ker A$ is finite-dimensional and the positive spectrum of $A^*A$ is separated from zero. Consequently $\|Aq\|^2\ge\gamma_0\|q\|^2$ on $(\ker A)^\perp$ for some $\gamma_0>0$.
\end{proof}

\begin{lemma}\label{lem:uniq}
\noindent $\Lc^0_T$ is injective.
\end{lemma}

\begin{proof}
\noindent Let $\Lc_T^0q=0$ and extend $q$ by zero to $\R$. For $t\ge T$, the field $P_\inc$ solves the homogeneous wave
equation with zero data at $t=T$, so $P_\inc=0$ for $t\ge T$. Let
$E=\{x:|x-z_j|>c_0T\ \forall j\}$, a nonempty open set. For $x\in E$ and $t<T$ we have $t-r_j/c_0<0$, so that
$q_j(t-r_j/c_0)=0$. Hence $P_\inc(x,t)=0$ for a.e.\ $(x,t)\in E\times\R$. Taking the Fourier transform in time,
\[
h_\omega(x):=\sum_{j=1}^M\hat q_j(\omega)\frac{e^{-i\omega r_j/c_0}}{4\pi r_j}=0\qquad(x\in E,\ \omega\in\R),
\]
where we used that $\hat q_j$ is entire and $h_\omega(x)$ is continuous in $(x,\omega)$. The function $h_\omega$ is real-analytic in the connected open set
$\R^3\setminus\{z_1,\dots,z_M\}$ and vanishes on $E$, so it vanishes identically. Since
$(\Delta+\omega^2/c_0^2)\big(e^{-i\omega r_j/c_0}/(4\pi r_j)\big)=-\delta_{z_j}$, we get
$\sum_j\hat q_j(\omega)\delta_{z_j}=0$. Hence $\hat q_j\equiv0$ and $q=0$.
\end{proof}

\begin{proof}[Proof of Proposition~\ref{prop:free}]
\noindent Let $V=(\ker A)^\perp$ and $F=\ker A$, which is finite-dimensional. By Lemma~\ref{lem:gram},
$\|\Lc_T^0v\|\ge\|Av\|\ge\sqrt{\gamma_0}\|v\|$ for $v\in V$. Suppose $\|\Lc_T^0q_n\|\to0$ with $\|q_n\|=1$, and write
$q_n=v_n+k_n$ with $v_n\in V$ and $k_n\in F$. Up to a subsequence, $k_n\to k$. Then
$\Lc_T^0v_n\to-\Lc_T^0k$, so $(v_n)$ is Cauchy and converges to some $v$. Hence $q_n\to v+k$, with
$\|v+k\|=1$ and $\Lc_T^0(v+k)=0$. This contradicts Lemma~\ref{lem:uniq}.
\end{proof}

\subsection{Reachability for the coupled system}\label{sec:proof}
\noindent We prove Theorem~\ref{thm:main} by comparing the terminal map with the
free-wave map of Proposition~\ref{prop:free}. The contribution of the
inclusion is compact, which gives closed range and a finite-dimensional
kernel. Injectivity of the full terminal map will then follow from a
separate time-translation argument.

\subsubsection{Compactness of the contribution of the inclusion}

\begin{proposition}\label{prop:compact}
\noindent Let $\Kc_Tq=(P_\sca(T),\partial_tP_\sca(T))$ and $\Cc_Tq=(u(T),\partial_tu(T))$. Then
$\Kc_T:L^2(0,T)^M\to H^1(\R^3)\times L^2(\R^3)$ and $\Cc_T:L^2(0,T)^M\to H^1(\Omega)^2$ are bounded. In particular,
$\Kc_T$ is compact into $\X^P$ and $\Cc_T$ is compact into $L^2(\Omega)^2$.
\end{proposition}

\begin{proof}
\noindent The bound for $\Kc_T$ is part of Theorem~\ref{thm:wp}. To obtain compactness
on the whole space, we also use finite propagation to deduce that all values of the
map have support in the fixed bounded set
$B=\{\dist(x,\Omega)\le c_0T\}$. The embeddings $H^1_B\hookrightarrow L^2$ (Rellich) and
$L^2_B\hookrightarrow H^{-1}(\R^3)$ (the adjoint of the compact restriction $H^1(\R^3)\to L^2(B)$) are compact.

\noindent For $\Cc_T$, write $u(T)=\int_0^Tk(T-s)P(s)|_\Omega\dd s$ with $k(t)=\tau^{-1}\sin(t/\tau)$. The
contribution of $P_\sca\in C([0,T];H^1)$ lies in $H^1(\Omega)$ and the one of $P_\inc$ is
\[
x\mapsto\sum_{j=1}^M\frac{(k*q_j)(T-r_j/c_0)}{4\pi r_j},\qquad x\in\Omega .
\]
All convolutions here are causal, then $k$ and $k'$ are extended by zero to negative times, and the values of the convolutions are zero
when their argument is negative. On $(0,T)$,
\[
 \partial_t(k*q_j)=k'*q_j,\qquad
 \partial_t(k'*q_j)=k'(0)q_j+k''*q_j.
\]
Both convolutions belong to $H^1(0,T)$, have zero trace at $0$, and
their $H^1$ norms are at most $C\|q_j\|_{L^2(0,T)}$.
Their extension by zero across $0$ is therefore locally $H^1$.
Polar coordinates centered at $z_j$, together with the positive lower
bound for $r_j$ on $\Omega$, bound the $H^1(\Omega)$ norm of each
displayed composition by these one-dimensional norms.
The same argument with $k'$ gives the incident contribution to
$\partial_tu(T)=\int_0^T k'(T-s)P(s)|_\Omega\dd s$; the scattered
contribution is already $H^1(\Omega)$. Notice the boundary term
$k'(0)q_j$ in the second derivative identity.
\end{proof}

\subsubsection{An abstract lemma}

\begin{lemma}\label{lem:semi}
\noindent Let $L_0:H_1\to H_2$ be a bounded-below operator between Hilbert spaces and $K:H_1\to H_2$ be compact. Then
$L_0+K$ has finite-dimensional kernel and closed range.
\end{lemma}

\begin{proof}
\noindent On $\ker(L_0+K)$ we have $\|q\|\le\gamma^{-1}\|L_0q\|=\gamma^{-1}\|Kq\|$, so the unit ball of the kernel
is compact and the kernel is finite-dimensional. Suppose $L_0+K$ is not bounded below on
$\ker(L_0+K)^\perp$. Then there are unit vectors $q_n$ in this space with $(L_0+K)q_n\to0$. Up to a
subsequence, $Kq_n\to y$, so $L_0q_n\to-y$. Thus $(q_n)$ is Cauchy and converges to a unit vector $q\in\ker(L_0+K)^\perp$
with $(L_0+K)q=0$, a contradiction. This proves that the range is closed.
The result is also the bounded-operator case of Kato's second stability
theorem \cite[Chapter~IV, \S5.3, Theorem~5.26, pp.~238--239]{Kat95}:
$L_0$ has closed range and zero kernel, hence is upper semi-Fredholm,
and the compact operator $K$ is $L_0$-compact.
No finite-codimension assumption on $\operatorname{Ran}L_0$ is required.
\end{proof}

\subsubsection{Conclusion of the proof}

\noindent \emph{(iii) and (ii).} By Theorem~\ref{thm:wp}, $\Lc_T^P=\Lc^0_T+\Kc_T$. Proposition~\ref{prop:free},
Proposition~\ref{prop:compact} and Lemma~\ref{lem:semi} give (ii). Let $\Pi_0$ be the orthogonal projection of
$\X^P$ onto $\Rc_T^0$, and let $(\Lc^0_T)^{-1}:\Rc^0_T\to L^2(0,T)^M$ be the bounded inverse. Then
\[
\Lc_T^P=S_T\Lc_T^0,\qquad S_T=I+\Kc_T(\Lc_T^0)^{-1}\Pi_0,
\]
and $S_T-I$ is compact. Hence $\Rc_T^P=S_T(\Rc^0_T)$.

\noindent \emph{(i).} In the full state space, write
\[
 \Lc_Tq=(\Lc_T^0q,0)+(\Kc_Tq,\Cc_Tq).
\]
The first map is bounded below by Proposition~\ref{prop:free}, and
the second is compact by Proposition~\ref{prop:compact}.
By Lemma~\ref{lem:semi}, $\Rc_T$ is closed and the kernel is
finite-dimensional. The point of the following argument is that a
nonzero control producing zero full terminal state would give infinitely
many independent delayed controls with the same property at a common
later time. To prove injectivity, let $q\in\ker\Lc_T$ and $\delta>0$. For $h\in[0,\delta]$ define $q^h\in L^2(0,T+\delta)^M$
by $q^h(t)=q(t-h)$ for $t\in(h,T+h)$ and $q^h=0$ otherwise. The system is autonomous and starts at rest,
so the full state generated by $q^h$ vanishes at time $T+h$. It remains zero up to $T+\delta$, since the
control vanishes there. Hence $q^h\in\ker\Lc_{T+\delta}$ for all $h\in[0,\delta]$.

\noindent Suppose $q\neq0$. For distinct $h_0,\dots,h_N$, a relation $\sum_kc_kq^{h_k}=0$ gives, after Fourier
transform, $\big(\sum_kc_ke^{-i\omega h_k}\big)\hat q(\omega)=0$. Since $\hat q$ is a nonzero vector of entire functions,
its zeros are isolated, so $\sum_kc_ke^{-i\omega h_k}\equiv0$ and $c=0$. Hence the $q^h$ span an
infinite-dimensional subspace of $\ker\Lc_{T+\delta}\subset\ker\Lc_{T+\delta}^P$. This contradicts (ii) at time
$T+\delta$, so $q=0$. With closedness of the range, the open mapping theorem gives (i).

\noindent \emph{(iv).} The first assertion is Proposition~\ref{prop:compact}. If $\Lc^P_Tq=\Lc^P_T\tilde q$, then
$q-\tilde q\in\ker\Lc^P_T$, so the resonator parts differ by an element of $\Cc_T(\ker\Lc_T^P)$, which is
finite-dimensional. Finally, suppose that $\Rc_T+F=\Rc^P_T\times L^2(\Omega)^2$ for some finite-dimensional $F$.
For $w\in L^2(\Omega)^2$, write $(0,w)=\Lc_Tq+f$ with $f\in F$. Then $\Lc_T^Pq\in\Pi F$, so $q$ lies in the
finite-dimensional space $(\Lc_T^P)^{-1}(\Pi F)$. Hence $w$ lies in a fixed finite-dimensional space,
a contradiction. Thus $\Rc_T$ has infinite codimension in $\Rc^P_T\times L^2(\Omega)^2$. \qed

\begin{remark}
\noindent The translation argument requires the \emph{full} state to vanish at time $T$. It does not show that
$\ker\Lc_T^P=\{0\}$. A nonzero element of $\ker\Lc_T^P$ would be a control that brings the acoustic field
to rest at time $T$ while leaving energy stored in the resonators. The distinction between reaching a zero instantaneous state and bringing a system with memory to rest also arises in the context of heat equations with memory, see Ivanov and Pandolfi~\cite{IP09}.
\end{remark}

\begin{remark}
\noindent By finite speed of propagation, $\supp P(\cdot,T)\subset\bigcup_j\overline B(z_j,c_0T)$. In
particular, $\Rc_T$ is not dense in $\X$, and the system is not approximately controllable in $\X$, whatever
$T$ and $M$ are.
\end{remark}

\subsection{Dual characterization}\label{sec:dual}
\noindent In this subsection the spaces are real. For fixed $b>0$,
the following continuous nondegenerate bilinear form identifies $\Hc$ with $\X'$ by a bounded isomorphism:
\[
\langle\xi,\Psi\rangle=c_0^{-2}\big(\langle\xi_2,\psi_1\rangle_{H^{-1},H^1}-(\xi_1,\psi_2)_{L^2}\big)
+b\big((\xi_4,\psi_3)_{L^2(\Omega)}-(\xi_3,\psi_4)_{L^2(\Omega)}\big),
\]
where $\xi=(\xi_1,\xi_2,\xi_3,\xi_4)\in\X$ and $\Psi=(\psi_1,\psi_2,\psi_3,\psi_4)\in\Hc$. For $\Psi_T\in\Hc$, let $(\varphi,v)$ solve the unforced system backward in time with the prescribed, generally, nonzero terminal data:
\begin{equation}\label{eq:adj}
\left\{
\begin{aligned}
&c_0^{-2}\partial_t^2\varphi-\Delta\varphi+\beta\1_\Omega(\varphi-v)=0\ \text{in }\R^3,\qquad
\tau^2\partial_t^2v+v-\varphi=0\ \text{in }\Omega,\\
&(\varphi,\partial_t\varphi,v,\partial_tv)(T)=\Psi_T .
\end{aligned}\right.
\end{equation}
\noindent Since \eqref{eq:sym} is symmetric, \eqref{eq:adj} is the same system as \eqref{eq:aug}, without sources. The spatial $H^1$ regularity alone does not define point values in three dimensions. We therefore define the observation operator through the state pairing and identify it with the classical traces whenever they exist.

\begin{proposition}\label{prop:green}
\noindent For $q\in L^2(0,T)^M$ and $\Psi_T\in\Hc$, we have $\langle\Lc_Tq,\Psi_T\rangle=(q,\Gamma_T\Psi_T)_{L^2(0,T)^M}$, where
$\Gamma_T:\Hc\to L^2(0,T)^M$ is the unique bounded map defined by this identity. Thus $\Gamma_T$ is the transpose of $\Lc_T$ for this pairing. In addition, whenever $\varphi$ is continuous in a neighbourhood
of $\{z_j\}\times[0,T]$ for every $j$, we have
\[
(\Gamma_T\Psi_T)_j(t)=\varphi(z_j,t),\qquad j=1,\dots,M .
\]
\end{proposition}

\begin{proof}
\noindent First replace each $\delta_{z_j}$ by a smooth spatial mollifier supported in a small neighborhood of $z_j$ outside $\overline\Omega$. For these regularized sources, the weak Green identity, justified by density from regular data, follows by multiplying the equations $\mathcal MZ''+\mathcal AZ=F$ by $\Psi=(\varphi,v)$, subtracting the adjoint equations multiplied by $Z$, and integrating in time.
The incident states converge in $C([0,T];\X^P)$ as the mollifier radius tends to zero, by continuity of spatial translations in the spaces of Lemma~\ref{lem:inc}. The regularized coupled corrections then converge in $C([0,T];\Hc)$ by the variation-of-constants estimate for \eqref{eq:W}. If $\varphi$ is continuous near the source
points, the averaged point evaluations converge to $\varphi(z_j,t)$. Passing to the limit gives
\[
\sum_{j=1}^M\int_0^Tq_j(t)\varphi(z_j,t)\dd t=\big[(\mathcal MZ',\Psi)-(\mathcal MZ,\Psi')\big]_0^T=\langle\Lc_Tq,\Psi_T\rangle .
\]
The general case follows by density and the boundedness of $\Lc_T$.
\end{proof}

\noindent The boundedness of $\Gamma_T$ is a \emph{hidden regularity} property, namely for adjoint terminal data in $\Hc$, the acoustic point traces at the prescribed exterior source locations are defined by transposition in $L^2(0,T)$.

\begin{theorem}[Dual statements]\label{thm:dual}
\noindent Let $T>0$, and let $\Rc_T^\perp\subset\Hc$ denote the annihilator with respect to the displayed state pairing. Then:
\begin{enumerate}[label=\textup{(\alph*)},leftmargin=2.2em]
\item $\Rc_T^\perp=\ker\Gamma_T=\{\Psi_T\in\Hc:\ (\Gamma_T\Psi_T)_j=0\text{ on }(0,T),\ j=1,\dots,M\}$.
\item A state $\xi\in\X$ is reachable if and only if there exists $C>0$ such that $|\langle\xi,\Psi_T\rangle|\le C\|\Gamma_T\Psi_T\|_{L^2(0,T)^M}$ for all $\Psi_T\in\Hc$.
\item \textup{(Observability)} There is $C>0$ such that, for all $\Psi_T\in\Hc$,
\[
\inf_{\Phi\in\ker\Gamma_T}\|\Psi_T-\Phi\|_{\Hc}\le C\Big(\sum_{j=1}^M\|(\Gamma_T\Psi_T)_j\|^2_{L^2(0,T)}\Big)^{1/2}.
\]
\item \textup{(Moment problem)} $\Gamma_T$ is onto: for every $g\in L^2(0,T)^M$ there exists $\Psi_T\in\Hc$ with
$\Gamma_T\Psi_T=g$, that is, with point traces $\varphi(z_j,\cdot)=g_j$ whenever these are defined pointwise.
\end{enumerate}
\end{theorem}

\begin{proof}
\noindent Part (a) follows directly from the defining identity in Proposition~\ref{prop:green}. Identifying $\Hc$ with $\X'$, we obtain (b) from Douglas' range-inclusion
lemma \cite{Dou66}, applied to $\Lc_T$ and the rank-one map
$\lambda\mapsto\lambda\xi$. Since $\Ran\Lc_T$ is closed by
Theorem~\ref{thm:main}(i), the closed-range theorem gives (c) and closedness of $\Ran\Gamma_T$. This range is dense because
$\Lc_T$ is injective, and hence it is all of $L^2(0,T)^M$, proving (d). Equivalently, for any $g$ in the latter space, the functional $\Lc_Tq\mapsto(q,g)$ is bounded on $\Rc_T$ by
Theorem~\ref{thm:main}(i). Its Hahn--Banach extension to $\X$ is represented by some $\Psi\in\Hc$, and then $\Gamma_T\Psi=g$.
\end{proof}

\section{Spectral analysis}\label{sec:spectral}

\noindent For spectral statements, the state spaces are complexified. Inner products are linear in the first argument, and the state pairing of Subsection~\ref{sec:dual} is extended sesquilinearly with that convention.

\noindent We study the energy generator and the outgoing pencil $F(\lambda)=I+a(\lambda)N_\lambda$. For the latter, we use two complementary arguments. Gohberg--Sigal theory gives the algebraic count on fixed contours and the small-$b$ asymptotics of fixed modes. The Markus--Matsaev comparison theorem gives the large-index distribution at fixed $b$, without estimates on individual Newtonian spectral gaps.

\subsection{The energy space and the generator}
\noindent The conserved energy controls the pressure gradient and the velocity, but contains no global $L^2$ norm of the pressure. We therefore use the homogeneous energy space for the spectral theorem. We return below to the inhomogeneous spaces required by the point-source control problem.

\noindent Let $\dot H^1(\R^3)$ be the completion of $C_c^\infty(\R^3)$ for $\|\nabla\cdot\|_{L^2}$, realized in $L^6(\R^3)$, and
\[
\Hc_E=\dot H^1(\R^3)\times L^2(\R^3)\times L^2(\Omega)\times L^2(\Omega),
\]
endowed with the energy norm $\|Z\|_E^2=2E$ (see \eqref{eq:energy}):
\[
\|(P,P',u,u')\|_E^2=\int_{\R^3}\big(c_0^{-2}|P'|^2+|\nabla P|^2\big)\dd x+\int_\Omega\big(\beta|P-u|^2+b|u'|^2\big)\dd x .
\]
This is a Hilbert norm equivalent to the product norm, because
$\|u\|_{L^2(\Omega)}\le\|P-u\|_{L^2(\Omega)}+C_\Omega\|\nabla P\|_{L^2}$ by Sobolev's embedding $\dot H^1\subset L^6$ and the
boundedness of $\Omega$. The operator
\[
\mathbb A\begin{pmatrix}P\\P'\\u\\u'\end{pmatrix}=\begin{pmatrix}P'\\c_0^2\big(\Delta P-\beta\1_\Omega(P-u)\big)\\u'\\ \tau^{-2}(P|_\Omega-u)\end{pmatrix},
\qquad D(\mathbb A)=\{Z\in\Hc_E:\ P'\in\dot H^1,\ \Delta P\in L^2\},
\]
is the generator of the homogeneous system \eqref{eq:aug} on $\Hc_E$.

\begin{theorem}[Spectrum of the resonator system]\label{thm:spec}
\begin{enumerate}[label=\textup{(\roman*)},leftmargin=2.2em]
\item $\mathbb A$ is skew-adjoint on $(\Hc_E,\|\cdot\|_E)$ and generates a unitary group.
\item $\sigma(\mathbb A)=\sigma_{\rm ess}(\mathbb A)=i\R$.
\item $\sigma_p(\mathbb A)=\emptyset$: the resonator system has no eigenvalues, including embedded eigenvalues. For all $Z,W\in\Hc_E$ the scalar correlation satisfies
$\lim_{T\to\infty}T^{-1}\int_0^T|(e^{t\mathbb A}Z,W)_E|^2\dd t=0$. In particular the only time-periodic finite-energy solution is zero.
\end{enumerate}
\end{theorem}

\begin{proof}
\noindent (i) The identity $\frac{\dd}{\dd t}E=0$ of Subsection~\ref{sec:reformulation} shows that
$\operatorname{Re}(\mathbb AZ,Z)_E=0$ for $Z\in D(\mathbb A)$. Since $\mathbb A$ is a bounded perturbation of the generator of the free wave group (in $\Hc_E$, $\mathbb B$ is bounded because $\dot H^1\subset L^2(\Omega)$ continuously), $\lambda-\mathbb A$ is onto for $|\operatorname{Re}\lambda|$ large. Hence both $\pm\mathbb A$ are maximal dissipative, $\mathbb A$ generates a unitary group, and $\mathbb A^*=-\mathbb A$ by Stone's theorem \cite{RS1}.

\noindent (ii) By (i), $\sigma(\mathbb A)\subset i\R$. Let $\omega\in\R\setminus\{0\}$, $k=\omega/c_0$, $\theta\in S^2$, $\chi\in C_c^\infty(\R^3)$ with
$\|\chi\|_{L^2}=1$, and $x_n\in\R^3$ with {$|x_n|/n\to\infty$}. Set $P_n(x)=n^{-3/2}\chi((x-x_n)/n)e^{ik\theta\cdot x}$ and
$Z_n=(P_n,i\omega P_n,0,0)/\|(P_n,i\omega P_n,0,0)\|_E$. For $n$ large, $\supp P_n\cap\Omega=\emptyset$, so the coupling
terms vanish. A direct computation gives $\|(\mathbb A-i\omega)Z_n\|_E=O(1/n)$, while $Z_n\rightharpoonup0$. Thus
$(Z_n)$ is a singular Weyl sequence, and $i\omega\in\sigma_{\rm ess}(\mathbb A)$. Since the essential spectrum is closed, $0$ belongs to it too.

\noindent (iii) Let $\mathbb AZ=\lambda Z$ with $Z=(P,P',u,u')\neq0$ and $\lambda=i\omega\in i\R$. Then $P'=\lambda P$, $u'=\lambda u$,
\begin{equation}\label{eq:eig}
P|_\Omega=(1+\tau^2\lambda^2)u,\qquad \Delta P-\beta\1_\Omega(P-u)=c_0^{-2}\lambda^2P .
\end{equation}
\emph{Case $\lambda=0$.} Then $P=u$ in $\Omega$ and $\Delta P=0$ in $\R^3$ with $P\in\dot H^1$, hence $P=0$ and $u=0$.

\noindent \emph{Case $\lambda^2=-\tau^{-2}$.} By \eqref{eq:eig}, $P=0$ a.e.\ in $\Omega$, hence $\nabla P=0$ a.e.\ in $\Omega$ and
$\Delta P=0$ in $\mathcal D'(\Omega)$. The second equation restricted to $\Omega$ gives $\beta u=0$, so $u=0$. Then
$\Delta P+\frac{1}{c_0^2\tau^2}P=0$ in $\R^3$ with $P\in L^2$ (since $\lambda P=P'\in L^2$), which forces $P=0$ by Fourier transform.

\noindent \emph{Case $\lambda\neq0$, $\lambda^2\neq-\tau^{-2}$.} Eliminating $u$, $P\in H^1(\R^3)$ solves
\begin{equation}\label{eq:helm}
\Delta P+k^2n(x,\omega)^2P=0\quad\text{in }\R^3,\qquad k=\omega/c_0,
\end{equation}
with $n^2$ given by \eqref{eq:index}, which is real and bounded. Outside a ball containing $\overline\Omega$, $P$ is an
$L^2$ solution of the Helmholtz equation. By Rellich's lemma \cite{CK19}, $P$ vanishes outside this ball. By
unique continuation for $\Delta+V$ with $V\in L^\infty$ \cite{JK85}, $P\equiv0$, and then $u=0$.
In all cases $Z=0$.

\noindent The last assertion follows from Wiener's theorem: since $\sigma_p(\mathbb A)=\emptyset$, every spectral measure of
$\mathbb A$ is continuous, so that
\[
\lim_{T\to\infty}\frac1T\int_0^T\big|(e^{t\mathbb A}Z,W)_E\big|^2\dd t=0\qquad\text{for all }Z,W\in\Hc_E
\]
{(see \cite[Sect.~XI.17]{RS3}). A nonzero periodic state $Z$ would have a continuous periodic correlation with $W=Z$, nonzero at $t=0$, whose squared modulus has positive time average.}
\end{proof}

\begin{proposition}
\label{prop:group-growth}
\noindent For fixed $b,c_0,\tau>0$ there is a constant $C$ such that, for all $t\in\R$,
\begin{equation}\label{eq:group-growth}
 \|e^{t\mathbb A}\|_{\Lc(\Hc)}
 +\|e^{t\mathbb A}\|_{\Lc(\X)}\le C(1+|t|).
\end{equation}
Consequently the controlled solution, extended by zero controls after $T$, satisfies
\begin{equation}\label{eq:reachable-growth}
 \|Z(t)\|_\X\le C_T(1+t)\|q\|_{L^2(0,T)^M},\qquad t\ge0.
\end{equation}
Its full-time and future Laplace transforms converge in $\X$ for every $\operatorname{Re}\lambda>0$.
\end{proposition}
\begin{proof}
\noindent For initial data $Z_0\in\Hc$, conservation of \eqref{eq:energy}
bounds $\|P_t(t)\|_{L^2}$, $\|\nabla P(t)\|_{L^2}$ and both
oscillator components by $C\|Z_0\|_\Hc$. For $u(t)$ use
\[
 \|u(t)\|_{L^2(\Omega)}
 \le\|P(t)-u(t)\|_{L^2(\Omega)}
      +C_\Omega\|\nabla P(t)\|_{L^2}.
\]
Moreover
$\|P(t)\|_{L^2}\le\|P(0)\|_{L^2}
 +|t|\sup_s\|P_t(s)\|_{L^2}$, giving the $\Hc$ bound.
The unforced Green identity for the pairing in
Subsection~\ref{sec:dual}, first for regular data and then by density, gives
\[
 \langle e^{t\mathbb A}\xi,\Psi\rangle
   =\langle\xi,e^{-t\mathbb A}\Psi\rangle,
 \qquad \xi\in\X,\quad\Psi\in\Hc.
\]
The bound on $\X$ follows by duality, since this pairing identifies $\X$ with $\Hc'$. This argument applies to every state in $\X$ as it does not require finite energy, which need not hold for point-source terminal states. Theorem~\ref{thm:wp} on $[0,T]$ and \eqref{eq:global-continuation} now give \eqref{eq:reachable-growth}; the asserted Bochner integrals converge by the integrability of $(1+t)e^{-\sigma t}$ for every $\sigma>0$.
The constants here may depend on $b$.
\end{proof}

\subsection{Frequency domain: Lippmann--Schwinger equation and passivity}
\noindent By Proposition~\ref{prop:group-growth}, the Laplace transform
$\hat P(\lambda)=\int_0^\infty e^{-\lambda t}P(t)\dd t$ converges in $L^2(\R^3)$ for $\operatorname{Re}\lambda>0$. Using the zero initial data in \eqref{eq:aug} and extending the controls by zero, we obtain
\begin{equation}\label{eq:laplace}
-\Delta\hat P+\frac{\lambda^2}{c_0^2}\hat P+a(\lambda)\1_\Omega\hat P=\sum_{j=1}^M\hat q_j(\lambda)\delta_{z_j},\qquad
a(\lambda)=\frac{b\lambda^2}{1+\tau^2\lambda^2},
\end{equation}
since $\hat u=\hat P|_\Omega/(1+\tau^2\lambda^2)$.
For a transform restarted at $T$ this last identity acquires the terminal-data terms derived in \eqref{eq:cb-terminal-helmholtz}. Let $G_\lambda(x)=e^{-\lambda|x|/c_0}/(4\pi|x|)$, so that $(-\Delta+\lambda^2/c_0^2)G_\lambda=\delta_0$.
Let $N_\lambda$ be the volume potential
\[
(N_\lambda f)(x)=\int_\Omega G_\lambda(x-y)f(y)\dd y,\qquad f\in L^2(\Omega).
\]
Then $\lambda\mapsto N_\lambda$ is an entire family of compact operators on $L^2(\Omega)$. Equation \eqref{eq:laplace} is equivalent to the Lippmann--Schwinger system
\begin{equation}\label{eq:LS}
\big(I+a(\lambda)N_\lambda\big)\phi=\phi_\inc,\qquad \phi_\inc=\sum_{j=1}^M\hat q_j(\lambda)G_\lambda(\cdot-z_j)\big|_\Omega,
\end{equation}
for $\phi=\hat P|_\Omega$, followed by $\hat P=\sum_j\hat q_jG_\lambda(\cdot-z_j)-a(\lambda)N_\lambda\phi$ in $\R^3$.

\begin{lemma}\label{lem:passive}
\noindent For $\operatorname{Re}\lambda>0$, the operator $I+a(\lambda)N_\lambda$ is invertible on $L^2(\Omega)$.
\end{lemma}

\begin{proof}
\noindent By the Fredholm alternative, it suffices to prove injectivity. If $\phi+a(\lambda)N_\lambda\phi=0$, then $w=-a(\lambda)N_\lambda\phi$ decays exponentially, satisfies $w|_\Omega=\phi$ and solves the homogeneous version of \eqref{eq:laplace}. Multiplying by $\overline w$, integrating and dividing by $\lambda$ gives
\[
\frac1\lambda\|\nabla w\|^2_{L^2}+\frac{\lambda}{c_0^2}\|w\|^2_{L^2}+b\,\frac{\lambda}{1+\tau^2\lambda^2}\|w\|^2_{L^2(\Omega)}=0 .
\]
The functions $\lambda\mapsto1/\lambda$ and $\lambda\mapsto\lambda/(1+\tau^2\lambda^2)=(\lambda^{-1}+\tau^2\lambda)^{-1}$ have
positive real part in $\{\operatorname{Re}\lambda>0\}$; they are positive-real functions, which expresses the passivity of the resonators. Taking real parts gives $w=0$, hence $\phi=0$.
\end{proof}

\subsection{Meromorphic continuation and scattering resonances}

\begin{theorem}[Meromorphic continuation]\label{thm:mero}
\noindent The family $\lambda\mapsto(I+a(\lambda)N_\lambda)^{-1}$, holomorphic in $\{\operatorname{Re}\lambda>0\}$, extends to a meromorphic family of bounded operators on $\C\setminus\{i/\tau,-i/\tau\}$, with finite-rank residues. Its poles, called the \emph{scattering resonances} of the inclusion \cite{DZ19}, satisfy:
\begin{enumerate}[label=\textup{(\roman*)},leftmargin=2.2em]
\item there are no poles in $\{\operatorname{Re}\lambda\ge0\}\setminus\{\pm i/\tau\}$;
\item the set of poles is symmetric with respect to the real axis;
\item the points $\pm i/\tau$ are not points of the Fredholm domain: $(1+\tau^2\lambda^2)(I+a(\lambda)N_\lambda)=(1+\tau^2\lambda^2)I+b\lambda^2N_\lambda$
is an entire family of operators which reduces to the compact operator $-\tau^{-2}bN_{\pm i/\tau}$ at $\lambda=\pm i/\tau$.
\end{enumerate}
Consequently, the Laplace transform of the control-to-field map,
\[
\hat P(x,\lambda)=\sum_{j=1}^M\mathcal G(x,z_j;\lambda)\,\hat q_j(\lambda),
\]
is represented by a Green function $\mathcal G$ meromorphic in
$\mathcal D_\tau:=\C\setminus\{\pm i/\tau\}$. This continuation is understood locally in space, and pointwise away from the source locations. It is holomorphic near every point of $\{\operatorname{Re}\lambda\ge0\}\cap\mathcal D_\tau$. The continued outgoing fields generally grow at spatial infinity in the left half-plane, in particular no continuation with values in global $L^2(\R^3)$ or $\X$ is claimed.
\end{theorem}

\begin{proof}
\noindent The family $\lambda\mapsto a(\lambda)N_\lambda$ is holomorphic on the connected open set $\C\setminus\{\pm i/\tau\}$, with compact values,
and $I+a(\lambda)N_\lambda$ is invertible for $\operatorname{Re}\lambda>0$ by Lemma~\ref{lem:passive}. The analytic Fredholm theorem
\cite[Thm.~VI.14]{RS1} gives the meromorphic continuation with finite-rank residues.

\noindent (i) At $\lambda=0$ we have $a(0)=0$. Let $\lambda=i\omega$ with $\omega\in\R\setminus\{0,\pm1/\tau\}$, and suppose
$\phi+a(\lambda)N_\lambda\phi=0$. Then $w=-a(\lambda)N_\lambda\phi$ solves \eqref{eq:helm} and satisfies the Sommerfeld radiation condition
associated with $e^{-i\omega|x|/c_0}/|x|$. Since $n^2$ is real, Green's formula on a large ball gives
$\operatorname{Im}\int_{|x|=R}\partial_rw\,\overline w\dd s=0$. The radiation condition then yields
$\int_{|x|=R}|w|^2\dd s\to0$. By Rellich's lemma $w$ vanishes outside a ball, by unique continuation $w\equiv0$, and so $\phi=w|_\Omega=0$.
Hence $I+a(\lambda)N_\lambda$ is invertible on $i\R\setminus\{\pm i/\tau\}$, and by continuity of the inverse it is invertible in a neighbourhood of each such point.

\noindent (ii) follows from $\overline{N_{\bar\lambda}f}=N_\lambda\overline f$ and $\overline{a(\bar\lambda)}=a(\lambda)$. (iii) is immediate.
\end{proof}

\subsection{The exact resonance equation and local counts}\label{sec:exactpoles}
\noindent Put $X=L^2(\Omega)$, $\mathcal D=\mathcal D_\tau$ and
$F(\lambda)=I+a(\lambda)N_\lambda$.
The resonances are the characteristic values of this exact outgoing pencil. For $\lambda\in\mathcal D\setminus\{0\}$, their equation is equivalently
\begin{equation}\label{eq:dynamic-eigenvalue}
 N_\lambda\phi=\mu(\lambda)\phi,\qquad
 \mu(\lambda)=-\frac1{a(\lambda)}
 =-\frac{\tau^2}{b}-\frac1{b\lambda^2},\qquad \phi\ne0.
\end{equation}
At $\lambda=0$ the pencil is the identity. If $\mu_j(\lambda)$ is a local simple eigenvalue branch of $N_\lambda$, then \eqref{eq:dynamic-eigenvalue} becomes
\begin{equation}\label{eq:dynamic-branch}
 1+\bigl(\tau^2+b\mu_j(\lambda)\bigr)\lambda^2=0.
\end{equation}
The same frequency must therefore enter the volume operator and the material coefficient. Replacing the volume operator by a frozen one is a comparison, to be justified by a contour estimate below. At multiple eigenvalues, we use the following finite-dimensional reduction. The static operator $N_0$ enters the counting asymptotics near the material frequencies.

\begin{proposition}\label{prop:exactpoles}
\noindent Let $U$ be a bounded open set whose closure is contained in $\mathcal D$. There is a finite square matrix $S_U(\lambda)$, holomorphic near $\overline U$, such that
\[
 F(\lambda)\text{ is invertible}\quad\Longleftrightarrow\quad
 d_U(\lambda):=\det S_U(\lambda)\ne0,\qquad \lambda\in U.
\]
The order of the zero of $d_U$ is the algebraic characteristic multiplicity of the corresponding pole.
Consequently, if a positively oriented simple closed contour $\Gamma$ and its interior lie in $U$, and $d_U\ne0$ on $\Gamma$, then
\begin{equation}\label{eq:exact-local-count}
 \frac1{2\pi i}\int_\Gamma\frac{d_U'(\lambda)}{d_U(\lambda)}\dd\lambda
\end{equation}
is the exact number of poles inside $\Gamma$, with algebraic multiplicities. If this integral equals one, there is exactly one characteristic value, of algebraic multiplicity one.
Outside the pole set, the outgoing forced problem is uniquely solvable for compactly supported sources whose free outgoing potentials restrict to $L^2(\Omega)$. This class includes the prescribed point-source array and compactly supported $H^{-1}$ data. The solution is understood in the local outgoing class of Theorem~\ref{thm:mero}.
\end{proposition}
\begin{proof}
\noindent Take an orthonormal basis of Newtonian eigenfunctions, whose completeness follows from the positivity and injectivity of $N_0$ (Lemma~\ref{lem:newtonform}).
Let $P_N$ project onto its first $N$ vectors, and put $Q_N=I-P_N$. The operators $a(\lambda)N_\lambda$, $\lambda\in\overline U$, form a compact set in operator norm, consisting of compact operators. Strong convergence $Q_N\to0$ therefore gives
\[
 \sup_{\lambda\in\overline U}
 \|Q_N a(\lambda)N_\lambda Q_N\|\longrightarrow0.
\]
Indeed, the convergence holds for each compact operator by finite-rank approximation, and a finite norm cover makes it uniform over the family. Choose $N$ so that the displayed supremum is less than one, and write $P=P_N$, $Q=Q_N$.
In the decomposition $X=PX\oplus QX$, write
\[
 F(\lambda)=\begin{pmatrix}A(\lambda)&B(\lambda)\\ C(\lambda)&D(\lambda)\end{pmatrix},
 \qquad D=I_{QX}+Q a(\lambda)N_\lambda Q.
\]
The Neumann series gives a holomorphic inverse of $D$ near $\overline U$.
Define the finite-dimensional Schur complement $S_U=A-BD^{-1}C$ on $PX$.
Then
\[
 \begin{pmatrix}I&-BD^{-1}\\0&I\end{pmatrix}
 F(\lambda)
 \begin{pmatrix}I&0\\-D^{-1}C&I\end{pmatrix}
 =\begin{pmatrix}S_U(\lambda)&0\\0&D(\lambda)\end{pmatrix}.
\]
The triangular factors are holomorphic and invertible.
They preserve characteristic multiplicities, while $D$ has none; see \cite[Theorem~C.10]{DZ19}. Thus the zero orders of $\det S_U$ are precisely the algebraic multiplicities of $F$.
The determinant is not identically zero on any component, by Theorem~\ref{thm:mero}. Formula~\eqref{eq:exact-local-count} is the ordinary scalar argument principle.
The final assertion is the Fredholm alternative.
\end{proof}

\begin{proposition}[Gohberg--Sigal counting and comparison]\label{prop:GS-count}
\noindent Let $U$ be a bounded simply connected domain with piecewise smooth positively oriented boundary $\Gamma$. Suppose that
$A_j(z)=I+K_j(z)$, $j=0,1$, are holomorphic near $\overline U$, with compact $K_j(z)$, and that $A_0$ is invertible on $\Gamma$. The total algebraic multiplicity of its characteristic values in $U$ is
\begin{equation}\label{eq:GS-index}
 \mathfrak n_\Gamma(A_0)
 =\operatorname{tr}\left[
   \frac1{2\pi i}\int_\Gamma A_0'(z)A_0(z)^{-1}\dd z
  \right].
\end{equation}
The contour integral is finite rank and its integrand need not be trace class. If
\begin{equation}\label{eq:GS-rouche}
 \sup_{z\in\Gamma}
 \|A_0(z)^{-1}(A_1(z)-A_0(z))\|<1,
\end{equation}
then $A_1$ is invertible on $\Gamma$ and
$\mathfrak n_\Gamma(A_1)=\mathfrak n_\Gamma(A_0)$.
In particular, a count of one gives exactly one algebraically simple characteristic value in $U$.
\end{proposition}
\begin{proof}
\noindent We provide the key ideas of the proofs for completeness. The analytic Fredholm theorem gives meromorphic inverses with finite-rank principal parts. Formula~\eqref{eq:GS-index} is the operator argument principle of \cite[Theorem~2.1]{GS71}. For $F$ it agrees with
\eqref{eq:exact-local-count} by the finite-dimensional reduction above. The pencils $A_t=A_0+t(A_1-A_0)$, $0\le t\le1$, are identity plus compact.
Condition~\eqref{eq:GS-rouche} makes all of them invertible on $\Gamma$. The contour index is constant along this homotopy, which gives the operator Rouch\'e theorem \cite[Theorem~2.2]{GS71} in the form used here.
\end{proof}

\noindent The proposition applies on regions whose closures avoid the material frequencies. At $\lambda_*=i/\tau$, the cleared pencil equals $-b\tau^{-2}N_{\lambda_*}$ and is not Fredholm. Its accumulating poles must therefore be studied on punctured neighborhoods. The same applies at $-i/\tau$.

\noindent At a characteristic value, the homogeneous outgoing problem has a nonzero solution. Algebraic simplicity gives a one-dimensional kernel, so the resonant field is determined up to a scalar. A first-order pole may have a residue of higher rank.

\noindent To count outgoing poles inside a contour $\Gamma$, one may first count
the roots of the simpler pencil $F^{\rm fr}_\zeta(\lambda)=I+a(\lambda)N_\zeta$,
in which the volume operator is evaluated at a fixed frequency $\zeta$.
Suppose $\Gamma$ and its interior lie in $\mathcal D$ and $F^{\rm fr}_\zeta$
is invertible on $\Gamma$. Proposition~\ref{prop:GS-count} transfers the
count to $F$ whenever
\begin{equation}\label{eq:frozen-rouche}
 \sup_{\lambda\in\Gamma}
 \left\|(F^{\rm fr}_\zeta(\lambda))^{-1}
 a(\lambda)(N_\lambda-N_\zeta)\right\|<1 .
\end{equation}
For $\zeta=0$, let $\nu_m$ be the $m$th eigenvalue of $N_0$, and let
$d=\dim\ker(N_0-\nu_m I)$ be its multiplicity.
On its eigenspace the frozen pencil acts by the scalar
$[1+(\tau^2+b\nu_m)\lambda^2]/[1+\tau^2\lambda^2]$. Its two simple
scalar zeros give the static reference frequencies
\begin{equation}\label{eq:static-reference-frequencies}
 \lambda_m^{\mathrm{st},\pm}=\pm i(\tau^2+b\nu_m)^{-1/2}.
\end{equation}
Each contributes $d$ to the frozen count. If $\Gamma$ encloses just one
such frequency and satisfies \eqref{eq:frozen-rouche} with $\zeta=0$, it
encloses outgoing resonances of total algebraic multiplicity $d$. Several
distinct poles may share that count. The frequencies in
\eqref{eq:static-reference-frequencies} lie on the imaginary axis, where
Theorem~\ref{thm:mero} excludes outgoing poles. The expansion of the
actual poles at fixed $b$ as $m\to\infty$ is proved in
Subsection~\ref{sec:body}, Theorem~\ref{thm:body}, formula~\eqref{eq:resasympt}.

\subsection{Resonances at the material frequencies}\label{sec:body}
\noindent Throughout this subsection and also for the radial calculations, we assume that the exterior $\Omega^e=\R^3\setminus\overline\Omega$ is connected. All inner products in the spectral analysis are complex and linear in the first variable. We set $\lambda_*=i/\tau$.
We introduce the contrast as a new spectral parameter. This change moves the accumulation at the material frequency to infinity, where the Newtonian eigenvalue counting law can be used:
\begin{equation}\label{eq:contrastcoord}
 s=-a(\lambda),\qquad
 \lambda=\lambda(s)=i(\tau^2+b/s)^{-1/2}
 =\lambda_*-\frac{ib}{2\tau^3s}+\frac{3ib^2}{8\tau^5s^2}+O(|s|^{-3}).
\end{equation}
In the local coordinate $w=1/s$, we use the holomorphic function
\[
 \Lambda(w)=i(\tau^2+bw)^{-1/2},\qquad \Lambda(0)=i/\tau,
\]
choosing the square-root branch with $(\tau^2+bw)^{1/2}=\tau$ at $w=0$. For finite $s$ of sufficiently large modulus, $\lambda(s)=\Lambda(1/s)$. Here $w=0$ corresponds to the limit $|s|\to\infty$. Since $\Lambda'(0)=-ib/(2\tau^3)\ne0$, this coordinate map is biholomorphic near $w=0$. On the punctured neighborhood $w\ne0$ it preserves characteristic multiplicities, and the pole equation is $(I-sN_{\lambda(s)})\phi=0$.

\begin{theorem}[Accumulation and counting with multiplicity]\label{thm:body}
\noindent Write $V=|\Omega|/(6\pi^2)$ and let $\nu_1\ge\nu_2\ge\cdots>0$ be the eigenvalues of $N_0$, repeated according to multiplicity. For sufficiently small $r_0>0$, the number $\mathcal N_+(r)$ of scattering poles in
$r<|\lambda-\lambda_*|<r_0$, counted algebraically, satisfies
\begin{equation}\label{eq:countphys}
 \mathcal N_+(r)\sim V\left(\frac{b}{2\tau^3r}\right)^{3/2}
 \qquad (r\downarrow0).
\end{equation}

\noindent The poles in the punctured disk admit an enumeration such that, as $m\to\infty$,

\begin{equation}\label{eq:resasympt}
 \lambda_m^+=\lambda_*-\frac{ib}{2\tau^3}\nu_m+o(\nu_m),
 \qquad \nu_m\sim(V/m)^{2/3}.
\end{equation}
In particular, $1/\tau-\operatorname{Im}\lambda_m^+\sim b\nu_m/(2\tau^3)$ and $0<-\operatorname{Re}\lambda_m^+=o(\nu_m)$. Complex conjugation gives the corresponding statements at $-i/\tau$.
\end{theorem}

\noindent To prove this theorem, we first identify the comparison operator. Write $\gamma$ for the trace and $\nu$ for the normal pointing from $\Omega$ into $\Omega^e$. Given $g\in H^{1/2}(\partial\Omega)$, denote its decaying exterior harmonic extension by $E_0g$ and put $D_0g=\partial_\nu E_0g$. More generally $E_\lambda g$ solves $(-\Delta+\lambda^2/c_0^2)E_\lambda g=0$ in $\Omega^e$ with trace $g$, with the outgoing convention defined by $G_\lambda$. Set $D_\lambda g=\partial_\nu E_\lambda g$. The maps $E_\lambda$ (with values locally in $H^1$ up to the boundary) and $D_\lambda:H^{1/2}\to H^{-1/2}$ are holomorphic near $\lambda_*$. Indeed, the exterior Dirichlet solution operator continues meromorphically, and outgoing uniqueness at the real wave number $-1/(c_0\tau)$ excludes a pole there; see \cite{CK19,LSFP}.

\begin{lemma}\label{lem:newtonform}
\noindent The form on $E=H^1(\Omega)$ given by
\[
 h_0[u,v]=\int_\Omega\nabla u\cdot\nabla\bar v\dd x
          -\langle D_0\gamma u,\gamma v\rangle_{\partial\Omega}
\]
is an equivalent Hilbert inner product. For the inclusion $J:(E,h_0)\to L^2(\Omega)$, put $H=J^*J$. Then $JJ^*=N_0$, and $H$ is positive, compact and injective. Its nonzero eigenvalues are the $\nu_m$. The reciprocals $\Lambda_m=\nu_m^{-1}$ satisfy
\begin{equation}\label{eq:staticcount}
 \#\{m:\Lambda_m\le R\}\sim V R^{3/2}\qquad(R\to\infty).
\end{equation}
\end{lemma}
\begin{proof}
\noindent For our choice of normal, Green's identity gives
\[
-\langle D_0g,g\rangle=\|\nabla E_0g\|_{L^2(\Omega^e)}^2.
\]
Gluing $u$ to $E_0\gamma u$ gives a function in $\dot H^1(\R^3)$. Sobolev's inequality on $\R^3$ and H\"older's inequality on $\Omega$ bound $\|u\|_{L^2(\Omega)}$ by a constant times $h_0[u,u]^{1/2}$. The trace theorem and boundedness of $D_0$ give the reverse norm bound. Rellich compactness and injectivity of $J$ give the stated properties of $H$.

\noindent For $f\in L^2(\Omega)$ extend $f$ by zero. Its whole-space Newton potential $U$ satisfies $-\Delta U=\1_\Omega f$, decays at infinity, and has matching traces and normal derivatives across $\partial\Omega$. Integration by parts gives $h_0[U|_\Omega,v]=(f,Jv)_{L^2}$, hence $JJ^*f=N_0f$. The nonzero eigenvalues of $JJ^*$ and $J^*J$ agree including multiplicities. The min--max principle applied to $h_0[u,u]/\|u\|_{L^2}^2$ bounds $\Lambda_m$ below by the $m$th Neumann Laplace eigenvalue and above by the $m$th Dirichlet eigenvalue, numbering both lists from $m=1$. For the lower bound the exterior term is nonnegative; for the upper bound take test spaces in $H_0^1(\Omega)$, where it vanishes. The Dirichlet and Neumann Weyl laws have the same leading constant $V$ in dimension three \cite{Ivrii16}. This proves \eqref{eq:staticcount}.
\end{proof}

\begin{remark}
\label{rem:radial-newtonian}
\noindent For $\Omega=B_R$, the Newtonian operator with kernel $1/(4\pi|x-y|)$ has radial eigenvalues
\begin{equation}\label{eq:radial-newtonian}
 \nu_n^{\mathrm{rad}}=\frac{R^2}{(n+\tfrac12)^2\pi^2},
       \qquad n=0,1,\ldots .
\end{equation}
For the spectrum on balls, see \cite{AGS24}. We recall the argument for this sequence with our normalization.
If $N_0\phi=\nu\phi$, matching the interior radial field to its exterior harmonic continuation $C/r$ gives, for $v=r\phi$,
\[
 -v''=\nu^{-1}v,\qquad v(0)=0,\qquad v'(R)=0.
\]
This separated Sturm--Liouville problem gives
\eqref{eq:radial-newtonian} and simplicity in the radial sector.

\noindent These eigenvalues do not occur in the nonradial sectors. For spherical harmonic degree $\ell\ge1$, the matching condition is $j_{\ell-1}(x)=0$, where $x=R/\sqrt\nu$ and $j_k$ is the spherical Bessel function. At $x=(n+\tfrac12)\pi$, its recurrence gives $j_k(x)=\sin(x)P_k(1/x)/x$, where
$P_0(y)=1$, $P_1(y)=y$, and $P_{k+1}(y)=(2k+1)yP_k(y)-P_{k-1}(y)$. Each $P_k$ is a nonzero polynomial with integer coefficients, whereas $1/x$ is transcendental. Hence $j_k(x)\ne0$ for every $k\ge0$. The eigenvalues in \eqref{eq:radial-newtonian} are therefore simple in
the full space $L^2(B_R)$. The static calculation does not settle the multiplicity of a pole of the frequency-dependent outgoing pencil. For a radial pole this is checked through the derivative of the matching determinant. Proposition~\ref{prop:radial} establishes simplicity in the radial sector.
\end{remark}

\noindent For the counting argument, we need a fixed positive reference operator and a correction with a norm limit at infinity. The following variational reduction provides this form. We verify the equivalence by block elimination so that algebraic multiplicities, as well as the kernels, are preserved.

\begin{lemma}\label{lem:dynpencil}
\noindent Let $E=(H^1(\Omega),h_0)$ and let $J:E\to L^2(\Omega)$ be the inclusion
of Lemma~\ref{lem:newtonform}. Thus $H=J^*J$ satisfies
$h_0[Hp,v]=(Jp,Jv)_{L^2(\Omega)}$. For $\lambda$ near $\lambda_*$ define
$\widetilde C(\lambda):E\to E$ by
\[
 h_0[\widetilde C(\lambda)p,v]
 =\frac{\lambda^2}{c_0^2}(Jp,Jv)_{L^2(\Omega)}
 -\langle(D_\lambda-D_0)\gamma p,\gamma v\rangle_{\partial\Omega},
 \qquad p,v\in E .
\]
Set $C(s)=\widetilde C(\lambda(s))$ with $\lambda(s)$ as in
\eqref{eq:contrastcoord}.
For sufficiently large $|s|$, the pencils $I-sN_{\lambda(s)}$ on $L^2(\Omega)$ and
\begin{equation}\label{eq:energy-pencil}
 L(s)=I-sH+C(s)\quad\text{on }E
\end{equation}
have the same characteristic values and algebraic multiplicities. The function $w\mapsto C(1/w)$, initially defined for $w\ne0$, has a holomorphic extension to $w=0$ with values in the compact operators. Writing $C_\infty$ for its value there, we have $C(s)=C_\infty+O(|s|^{-1})$ in operator norm as $|s|\to\infty$.
\end{lemma}
\begin{proof}
\noindent Set $\lambda=\lambda(s)$ and denote the interior pressure by $p$.
Since $s=-a(\lambda)$, eliminating the outgoing exterior field in
the homogeneous problem \eqref{eq:laplace} gives
\[
 (-\Delta+\lambda^2/c_0^2)p=sp\quad\text{in }\Omega,\qquad
 \partial_\nu p=D_\lambda\gamma p\quad\text{on }\partial\Omega .
\]
Testing against $v\in E$ and integrating by parts, we obtain
\[
 \begin{aligned}
 0&=\int_\Omega\nabla p\cdot\nabla\bar v\dd x
    -\langle D_\lambda\gamma p,\gamma v\rangle_{\partial\Omega}
    +(\lambda^2/c_0^2-s)(Jp,Jv)_{L^2}\\
  &=h_0[p,v]-s\,h_0[Hp,v]+h_0[C(s)p,v]=h_0[L(s)p,v].
 \end{aligned}
\]
Thus $L(s)p=0$ is precisely the weak transmission problem. The term
$-sH$ comes from the contrast, while $C(s)$ accounts for the frequency
dependence of the volume equation and the exterior boundary condition.

\noindent To check compactness of the boundary contribution to $C(s)$, observe that the difference $w=E_\lambda g-E_0g$ has zero trace and satisfies $-\Delta w=-(\lambda^2/c_0^2)E_\lambda g$ in a collar of $\partial\Omega$. Local boundary regularity on a smaller collar gives an $H^2$ bound for $w$ by $C\|g\|_{H^{1/2}}$, uniformly near $\lambda_*$. Its normal derivative thus lies in $H^{1/2}(\partial\Omega)$, compactly embedded in $H^{-1/2}(\partial\Omega)$. The volume part is a multiple of $H$. Holomorphy and \eqref{eq:contrastcoord} now give the asserted estimate with $C(s)=\widetilde C(\lambda(s))$ and $C_\infty=\widetilde C(\lambda_*)$.

\noindent Put $B_\lambda=I+\widetilde C(\lambda)$, so that $L(s)=B_{\lambda(s)}-sJ^*J$. At $\lambda_*$, a null vector glues to an outgoing homogeneous free-space Helmholtz solution and hence vanishes by Rellich's lemma and unique continuation. Since $B_{\lambda_*}$ is identity plus compact, its inverse exists and remains holomorphic nearby. Solving with a volume source $f$ gives $B_\lambda p=J^* f$, so
\[
 N_\lambda=JB_\lambda^{-1}J^* .
\]
\noindent This follows first by gluing to the free outgoing volume solution, or equivalently by integration by parts for $G_\lambda*(\1_\Omega f)$. Finally, with $\lambda=\lambda(s)$ consider on $E\oplus L^2(\Omega)$ the block pencil
\[
 \begin{pmatrix}B_\lambda&sJ^*\\ J&I\end{pmatrix}.
\]
\noindent Eliminating the lower diagonal block gives $B_\lambda-sJ^*J=L(s)$ and eliminating the upper diagonal block gives $I-sJB_\lambda^{-1}J^*=I-sN_\lambda$. Both eliminations use holomorphic invertible triangular factors and leave a holomorphically invertible complementary block. Hence they preserve all root chains and algebraic multiplicities.
\end{proof}

\noindent The role of the exterior Dirichlet-to-Neumann map differs from that in the high-contrast problem of Li and Sini \cite{LSFP}. There the contrast, denoted here by $\varepsilon$, multiplies the exterior DN map. Fixing a bounded frequency window and taking $\varepsilon$ sufficiently small gives a Gohberg--Sigal comparison near each reference Neumann eigenspace. A simple nonzero Neumann frequency gives one nearby simple pole; a multiple eigenspace gives a cluster with the same total algebraic multiplicity. The threshold for $\varepsilon$ may depend on the chosen window.

\noindent Here $b,c_0,\tau$ remain fixed, while $s\to\infty$ and $\lambda(s)\to\lambda_*=i/\tau$. Lemma~\ref{lem:dynpencil} retains the
exact outgoing operator. The dynamic volume and boundary terms belong
to $C(s)$, which tends to the compact operator $C_\infty$. A Gohberg--Sigal comparison on a contour $\Gamma_m$ isolating
$\Lambda_m=\nu_m^{-1}$ would require, for example,
\[
 \sup_{s\in\Gamma_m}\|(I-sH)^{-1}C(s)\|<1,
 \qquad
 \|(I-sH)^{-1}\|=\sup_k\frac{\Lambda_k}{|\Lambda_k-s|}.
\]
Compactness of $C_\infty$ gives no rate relative to individual spectral gaps, and the Weyl law does not bound these gaps from below. We therefore use Markus--Matsaev to compare the counting functions of the exact pencil and $I-sH$, without separating individual reference eigenvalues.

\begin{lemma}[Spectral comparison at infinity]\label{lem:MMspecial}
\noindent Let $H$ be a positive, compact, injective operator on an
infinite-dimensional Hilbert space, with eigenvalues $\nu_m>0$. Suppose that $C(s)$ is holomorphic for $|s|>R_0$, takes compact values, and converges in operator norm to a compact operator $C_\infty$ as $|s|\to\infty$. Write $\Lambda_m=\nu_m^{-1}$ and $N_{\rm st}(R)=\#\{m:\Lambda_m\le R\}$, counting multiplicities. For each $0<\theta<\pi/2$ there is $\rho_\theta>R_0$ such that the characteristic values of $I-sH+C(s)$ in $\{|\arg s|<\theta,\ |s|>\rho_\theta\}$ are discrete. If $N_\theta(R)$ counts them algebraically for $\rho_\theta<|s|\le R$, then, for $0<\varepsilon<1$ and $R\ge R_\varepsilon$,
\begin{equation}\label{eq:MMcomparison}
 \big|N_\theta(R)-\{N_{\rm st}(R)-N_{\rm st}(\rho_\theta)\}\big|
 \le A\{N_{\rm st}((1+\varepsilon)R)-N_{\rm st}((1-\varepsilon)R)\}+B.
\end{equation}
Here $A$ and $B$ are independent of $R$ and $\varepsilon$.
\end{lemma}
\begin{proof}
\noindent This is the degree-one case of \cite[Theorem~1.1, p.~391]{MM85}. Its reference pencil is $L_0(s)=I-sH$, and its perturbation is written there as $S(s)=T_0F_0(s)+Q_0(s)$, with $L=L_0-S$. In the present notation the exact identification is
\[
 T_0=-C_\infty,\qquad F_0(s)=I,\qquad
 Q_0(s)=C_\infty-C(s).
\]
The operator $H$ is normal and has zero kernel. The characteristic values of $I-sH$ are the positive numbers $\Lambda_m$, with no finite accumulation. The operator $T_0$ is compact, $F_0$ is bounded and holomorphic, and $Q_0$ is bounded and holomorphic on every sector
$\{|\arg s|<2\theta,\ |s|>R_0\}$ after increasing $R_0$;
moreover $\|Q_0(s)\|\to0$ uniformly there. These are exactly the hypotheses required in that theorem. Its comparison estimate gives \eqref{eq:MMcomparison}, with the same lower cutoff for the two counting functions.
\end{proof}

\begin{proof}[Proof of Theorem~\ref{thm:body}]
\noindent \emph{Step 1. Counting in a sector.}
Lemmas~\ref{lem:newtonform} and~\ref{lem:dynpencil} verify all the assumptions of Lemma~\ref{lem:MMspecial}, with
\[
 N_{\rm st}(R)\sim V R^{3/2},\qquad
 V=\frac{|\Omega|}{6\pi^2},\qquad
 \|C(s)-C_\infty\|=O(|s|^{-1}).
\]
Fix $\varepsilon\in(0,1)$ and divide
\eqref{eq:MMcomparison} by $V R^{3/2}$. The Weyl law gives
\[
 \limsup_{R\to\infty}
 \left|\frac{N_\theta(R)}{V R^{3/2}}-1\right|
 \le A\big\{(1+\varepsilon)^{3/2}
                    -(1-\varepsilon)^{3/2}\big\}.
\]
Letting $\varepsilon\downarrow0$ proves
$N_\theta(R)\sim V R^{3/2}$. This is the implication formalized in \cite[Theorem~1.3, pp.~391--392]{MM85}. Here the required regularity of the reference counting function follows directly from its Weyl law.

\noindent In particular, the counting law proves the existence of infinitely many characteristic values of the exact outgoing pencil, counted algebraically.

\noindent \emph{Step 2. Exclusion outside the sector.}
By Lemma~\ref{lem:dynpencil}, $C(s)\to C_\infty$ in norm uniformly in
$\arg s$. To exclude further characteristic values, write
$R_s=(I-sH)^{-1}$ for $|\arg s|\ge\theta$. Since $H$ is compact,
self-adjoint and injective, $E$ has an $h_0$-orthonormal basis $(e_k)$
with $He_k=\nu_ke_k$ and $\nu_k>0$. For $v\in E$ the spectral expansion is
\[
 R_sv=\sum_{k\ge1}\frac{h_0[v,e_k]}{1-s\nu_k}\,e_k,\qquad
 \|R_s\|\le\frac{1}{\sin\theta}.
\]
Indeed, $|1-s\nu_k|\ge\sin\theta$ in this region. For each fixed $k$,
$|1-s\nu_k|\ge |s|\nu_k-1\to\infty$. Let $P_N$ be the orthogonal
projection onto $\operatorname{span}\{e_1,\ldots,e_N\}$. Then
$\|R_sP_N\|\to0$ for fixed $N$, and
$\|R_s(I-P_N)v\|\le(\sin\theta)^{-1}\|(I-P_N)v\|$.
Taking $N$ large and then $|s|$ large proves strong convergence to zero,
uniformly in these angles. Operator-norm convergence of $R_s$ itself
fails since $|1-s\nu_k|^{-1}\to1$ as $k\to\infty$ for every fixed $s$.

\noindent Compactness gives $\|(I-P_N)C_\infty\|\to0$, so the same
decomposition yields
\[
 \|R_sC(s)\|\le \|R_sP_N\|\,\|C_\infty\|
 +\frac{\|(I-P_N)C_\infty\|+\|C(s)-C_\infty\|}{\sin\theta}
 .
\]
Taking the upper limit as $|s|\to\infty$ and then letting $N\to\infty$
gives $\|R_sC(s)\|\to0$. The Neumann series now shows that
\[
 L(s)=(I-sH)\big[I+(I-sH)^{-1}C(s)\big]
\]
is invertible outside the sector for sufficiently large $|s|$.
Since $\theta>0$ can be arbitrarily small, every sequence of characteristic values escaping to infinity satisfies $\arg s\to0$.

\noindent \emph{Step 3. Indexed asymptotics.}
List all sufficiently large characteristic values $s_m$ in increasing order of modulus, repeating each according to its algebraic multiplicity. Steps 1--2 give
\[
 |s_m|\sim(m/V)^{2/3},\qquad \arg s_m\to0.
\]
\noindent For example, inversion of the counting law follows by bounding the count at $(1\pm\delta)(m/V)^{2/3}$ for each fixed $\delta>0$ and then letting $\delta\downarrow0$. This argument also handles repeated characteristic values. Since
$\Lambda_m\sim(m/V)^{2/3}$, we conclude that
\begin{equation}\label{eq:indexcomparison}
 \frac{s_m}{\Lambda_m}\longrightarrow1,
 \qquad \frac1{s_m}=\nu_m(1+o(1)).
\end{equation}
Changing the finite lower cutoff changes the numbering by only a fixed integer, which does not affect this relation.

\noindent \emph{Step 4. The physical spectral parameter.}
The analytic change of variables \eqref{eq:contrastcoord} gives
\[
 \lambda_m^+
 =\frac{i}{\tau}-\frac{ib}{2\tau^3s_m}+O(|s_m|^{-2})
 =\frac{i}{\tau}-\frac{ib}{2\tau^3}\nu_m+o(\nu_m).
\]
\noindent The equivalence of pencils in Lemma~\ref{lem:dynpencil} and the nonzero derivative of the change of variables preserve algebraic multiplicity. This enumeration includes every outgoing pole sufficiently close to
$i/\tau$. Moreover
\[
 |\lambda(s)-\lambda_*|
 =\frac{b}{2\tau^3|s|}\big(1+O(|s|^{-1})\big),
\]
so comparison with circles of radii $(1\pm\delta)b/(2\tau^3r)$ gives \eqref{eq:countphys} after $r\downarrow0$ and then $\delta\downarrow0$. The strict sign of the damping and the conjugate family follow from Theorem~\ref{thm:mero}.
\end{proof}

\begin{corollary}\label{cor:frozen-spectrum}
\noindent Let $N_*=N_{i/\tau}$. Its nonzero eigenvalues admit an enumeration $\mu_m^*$, with algebraic multiplicities and in decreasing order of modulus, such that
\begin{equation}\label{eq:frozen-weyl}
 \mu_m^*\sim\nu_m\sim(V/m)^{2/3},\qquad m\to\infty.
\end{equation}
\noindent Consequently, the enumeration in Theorem~\ref{thm:body} also satisfies
\[
 \lambda_m^+=\frac{i}{\tau}
 -\frac{ib}{2\tau^3}\mu_m^*+o(\nu_m).
\]
\end{corollary}
\begin{proof}
\noindent In Lemma~\ref{lem:dynpencil}, set
$B_*=I+C_\infty$. This operator is invertible and
$N_*=JB_*^{-1}J^*$. The same block elimination shows that
$I-sN_*$ and $B_*-sH=I-sH+C_\infty$ have the same characteristic values and algebraic multiplicities. Lemma~\ref{lem:MMspecial}, with constant correction $C_\infty$, and the angular exclusion in the proof
of Theorem~\ref{thm:body} give $1/\mu_m^*\sim1/\nu_m$.
Substitution in \eqref{eq:resasympt} proves the last assertion.
\end{proof}

\begin{remark}[Scope of the index asymptotic]\label{rem:indexscope}
\noindent Theorem~\ref{thm:body} enumerates all poles in a sufficiently small punctured neighborhood of each material frequency. Formula \eqref{eq:resasympt} concerns their ordered distribution as $m\to\infty$. It gives neither a remainder at a prescribed finite index nor a one-to-one correspondence of simple modes with Newtonian eigenfunctions.
Corollary~\ref{cor:frozen-spectrum} gives another leading description of the same collection, without a sharper correspondence between individual poles and frozen eigenvalues. Finer subfamilies may occur within this enumeration. Poles elsewhere in $\mathcal D$ are governed
by the same exact equation \eqref{eq:dynamic-eigenvalue}; the local counting and residue formulas apply to them as well.
\end{remark}

\noindent Related spectral problems arise in dielectric resonance theory. Ghandriche and Sini~\cite{GS22} use resonating dielectric particles for photo-acoustic imaging in the two-dimensional TM model. For the full
Maxwell system, Ammari, Li, and Zou~\cite{ALZ23} and Cao, Ghandriche, and Sini~\cite{CGS23} characterize high-index dielectric resonances through static volume operators. The latter work also treats clusters of particles and obtains the required contrast near a Lorentz material resonance. Accumulation at poles of a material law is also established in dispersive spectral theory. Engstr\"om, Langer, and Tretter~\cite{ELT17} study rational Nevanlinna operator functions, with applications to Bloch modes
of Lorentz photonic crystals. Engstr\"om and Torshage
\cite[Theorems~4.6 and~4.8]{ET18} give conditions for complex
eigenvalues of rational operator functions to accumulate at finite poles
and at infinity. For open optical systems, Sehmi, Langbein, and Muljarov~\cite{SLM20} study outgoing Drude--Lorentz resonances; their spherical examples exhibit infinite families associated with material poles. In the present fixed-body acoustic problem, Lemma~\ref{lem:dynpencil} retains the exact frequency dependence and the exterior radiation condition in $I-sH+C(s)$, with compact limit
$C_\infty$ and the Weyl constant is that of $H$. Theorem~\ref{thm:body} then counts all poles near each material frequency, with algebraic multiplicities, and Theorem~\ref{thm:width} determines their asymptotic radiative widths for smooth inclusions with connected exterior.

\subsection{Fixed nonstatic modes and small coupling}\label{sec:smallcoupling}
\noindent In contrast to Subsection~\ref{sec:body}, in this subsection $\Omega,c_0,\tau$ are fixed,
$b\to0$, and the selected nonstatic eigenspace is fixed. Write
$F_b(\lambda)=I+b\lambda^2(1+\tau^2\lambda^2)^{-1}N_\lambda$.

\begin{theorem}[Resonances from a fixed nonstatic eigenspace]
\label{thm:smallcoupling}
\noindent Let $\mu\ne0$ be an eigenvalue of $N_*=N_{i/\tau}$ with algebraic multiplicity $d$, and put $t_\mu=-i\mu/(2\tau^3)$.
Choose a disk $D_\mu$ centered at $t_\mu$ whose closure contains neither zero nor another characteristic value of
$2i\tau t I-\tau^{-2}N_*$. For all sufficiently small $b>0$, the region $i/\tau+bD_\mu$ contains exactly $d$ outgoing resonances, counted algebraically. They satisfy
\begin{equation}\label{eq:smallcoupling-cluster}
 \lambda_{\mu,\ell}(b)
 =\frac{i}{\tau}-\frac{ib}{2\tau^3}\mu+o(b),
 \qquad \ell=1,\ldots,d.
\end{equation}
If $d=1$, the pole is simple for small $b>0$, its location extends analytically to $b=0$, and
\begin{equation}\label{eq:smallcoupling-simple}
 \lambda_\mu(b)
 =\frac{i}{\tau}-\frac{ib}{2\tau^3}\mu+O(b^2).
\end{equation}
The admissible bound on $b$ may depend on the selected eigenvalue and disk. Complex conjugation gives the corresponding statement near
$-i/\tau$.
\end{theorem}
\begin{proof}
\noindent We set $\lambda=\lambda_*+bt$, where we recall that $\lambda_*=i/\tau$. The rescaled pencil
\begin{align*}
 \mathcal A_b(t)
 &:=\frac{1+\tau^2(\lambda_*+bt)^2}{b}\,I
       +(\lambda_*+bt)^2N_{\lambda_*+bt}\\
 &=\bigl(2i\tau t+\tau^2bt^2\bigr)I
       +(\lambda_*+bt)^2N_{\lambda_*+bt}
\end{align*}
extends holomorphically to $b=0$, with
\begin{equation}\label{eq:smallcoupling-limit}
 \mathcal A_0(t)=2i\tau t I-\tau^{-2}N_*.
\end{equation}
The limiting pencil retains the volume operator at the material frequency. The rescaling has reduced the problem to a comparison on a fixed contour, even though its image in the physical frequency variable shrinks with the coupling.
On a neighborhood of $\overline D_\mu$, the scalar
$\alpha_b(t)=2i\tau t+\tau^2bt^2$ is nonzero for small $b$.
The normalized pencils $\widehat{\mathcal A}_b(t)=\alpha_b(t)^{-1}\mathcal A_b(t)$ are identity plus compact and converge to $\widehat{\mathcal A}_0(t)$ uniformly in operator norm there. Since the latter is invertible on $\partial D_\mu$, Proposition~\ref{prop:GS-count} gives the same total multiplicity $d$. The changes of variable and nonzero scalar factors preserve characteristic multiplicities. For small positive $b$, the region
$\lambda_*+bD_\mu$ excludes both material frequencies, so its roots are poles of the original outgoing inverse. Applying this comparison on arbitrarily small disks around $t_\mu$ gives \eqref{eq:smallcoupling-cluster}.

\noindent If $d=1$, the Riesz projection of $N_\lambda$ around $\mu$ is holomorphic and has rank one near $\lambda_*$. It defines a holomorphic eigenvalue branch $\eta_\mu(\lambda)$ with
$\eta_\mu(\lambda_*)=\mu$. The scalar equation
\[
 q(\lambda,b):=1+\bigl(\tau^2+b\eta_\mu(\lambda)\bigr)\lambda^2=0
\]
satisfies $\partial_\lambda q(\lambda_*,0)=2i\tau$ and
$\partial_bq(\lambda_*,0)=-\mu/\tau^2$. The analytic implicit function theorem gives $\lambda_\mu'(0)=-i\mu/(2\tau^3)$ and hence \eqref{eq:smallcoupling-simple}. Its uniqueness and simplicity in the specified region also follow from the algebraic count of one.
\end{proof}

\noindent Theorem~\ref{thm:smallcoupling} concerns a fixed eigenspace as $b\to0$ while Theorem~\ref{thm:body} concerns all sufficiently near poles at fixed $b$ as their index tends to infinity. However, the residue construction in Section~\ref{sec:rescontrol} applies to the poles obtained by either argument whenever its stated coupling and multiplicity conditions hold.

\subsection{Radiative widths and spherical resonances}\label{sec:width}
\begin{theorem}[Width of a body resonance]\label{thm:width}
\noindent Write $\lambda_m^+=x_m+iy_m$ and take $\phi_m\in\ker F(\lambda_m^+)$ with $\|\phi_m\|_{L^2(\Omega)}=1$. With the Fourier transform $\widehat f(\xi)=\int_\Omega e^{-i\xi\cdot z}f(z)\dd z$,
\begin{equation}\label{eq:width}
 -x_m=\frac{b}{32\pi^2 c_0\tau^4}
 \int_{\mathbb S^2}\left|\widehat{\phi_m}\big((y_m/c_0)\theta\big)\right|^2\dd\theta
 \,(1+o(1)).
\end{equation}

\noindent The asymptotic holds as $m\to\infty$ for any choice of normalized eigenfields, including those at multiple poles.

\end{theorem}
\begin{proof}
\noindent Suppress the superscript $+$ and put $\lambda_*=i/\tau$.
By \eqref{eq:dynamic-eigenvalue} and \eqref{eq:resasympt},
\[
 N_{\lambda_m}\phi_m=\mu(\lambda_m)\phi_m,\qquad
 \mu(\lambda_m)=-\frac{1+\tau^2\lambda_m^2}{b\lambda_m^2}
 \longrightarrow0 .
\]
Indeed, the numerator tends to $1+\tau^2\lambda_*^2=0$ and the
denominator to $-b/\tau^2\ne0$. Normalization then gives
\[
 \|N_{\lambda_*}\phi_m\|_2
 \le \|N_{\lambda_*}-N_{\lambda_m}\|+|\mu(\lambda_m)|\longrightarrow0 .
\]
Every weak subsequential limit $\phi$ satisfies $N_{\lambda_*}\phi=0$.
Applying $-\Delta+\lambda_*^2/c_0^2$ in $\mathcal D'(\Omega)$ gives
$\phi=0$. Weak compactness of the unit ball thus gives
$\phi_m\rightharpoonup0$.

\noindent To estimate an error on the scale of $|x_m|$, vary only the real
part of the frequency. Analyticity gives the exact identity
\[
 N_{\lambda_m}=N_{iy_m}+x_m A_m,\qquad
 A_m=\int_0^1N'_{iy_m+tx_m}\dd t .
\]
The segment shrinks to $\lambda_*$, so $A_m\to N'_{\lambda_*}$ in norm.
The kernel of $N'_{\lambda_*}$ is
$-e^{-\lambda_*|z-z'|/c_0}/(4\pi c_0)$, square integrable on
$\Omega\times\Omega$. Compactness and weak convergence imply
\[
 |(A_m\phi_m,\phi_m)|
 \le\|A_m-N'_{\lambda_*}\|+\|N'_{\lambda_*}\phi_m\|_2=o(1).
\]
Taking the inner product of the eigenvalue equation with $\phi_m$ gives
$\mu(\lambda_m)=(N_{iy_m}\phi_m,\phi_m)+x_m(A_m\phi_m,\phi_m)$.
Since $\lambda_m^{-2}=(x_m-iy_m)^2/|\lambda_m|^4$, the imaginary part of
$-\tau^2/b-1/(b\lambda_m^2)$ is $2x_my_m/(b|\lambda_m|^4)$.
The contribution $x_m\operatorname{Im}(A_m\phi_m,\phi_m)$ is $o(|x_m|)$, so
\begin{equation}\label{eq:width-balance}
 \frac{2x_my_m}{b|\lambda_m|^4}
 =\operatorname{Im}(N_{iy_m}\phi_m,\phi_m)_{L^2}+o(|x_m|).
\end{equation}
For $\kappa=y/c_0>0$, integration over the unit sphere gives
$\int_{\mathbb S^2}e^{i\kappa\theta\cdot z}\dd\theta=4\pi\sin(\kappa|z|)/(\kappa|z|)$, with its continuous value at $z=0$. The sine part of $G_{iy}$ consequently yields
\[
 \operatorname{Im}(N_{iy}f,f)_{L^2}
 =-\frac{y}{16\pi^2 c_0}\int_{\mathbb S^2}|\widehat f((y/c_0)\theta)|^2\dd\theta .
\]
Put $\eta_m=\operatorname{Im}(A_m\phi_m,\phi_m)=o(1)$. Moving the
remainder $x_m\eta_m$ in \eqref{eq:width-balance} to the left gives
\[
 (-x_m)\left(\frac{2y_m}{b|\lambda_m|^4}-\eta_m\right)
 =\frac{y_m}{16\pi^2c_0}
    \int_{\mathbb S^2}|\widehat{\phi_m}((y_m/c_0)\theta)|^2\dd\theta .
\]
The factor in parentheses tends to $2\tau^3/b>0$. Division gives
\eqref{eq:width} with relative error $o(1)$, even if $|x_m|$ is much
smaller than $|\lambda_m-\lambda_*|$.
\end{proof}

\begin{proposition}[Spherical modes near the material frequencies]\label{prop:radial}
\noindent Let $\Omega=B_R$ and $Q_n=(n+\tfrac12)\pi/R$ for $n=0,1,2,\ldots$. For each sufficiently large integer $n$ there is a radial pole $\lambda_n^{\rm rad}$ near $i/\tau$ satisfying
\begin{align}
 \operatorname{Im}\lambda_n^{\rm rad}
   &=\tau^{-1}-\frac{b}{2\tau^3Q_n^2}+O(Q_n^{-4}),\label{eq:ball-freq}\\
 \operatorname{Re}\lambda_n^{\rm rad}
   &=-\frac{b}{c_0R\tau^4Q_n^4}+O(Q_n^{-6}).\label{eq:ball-width}
\end{align}
\noindent For sufficiently large $n$, these poles are distinct and algebraically simple for the outgoing pencil restricted to the radial subspace. However, possible coincidences with other angular sectors are not excluded. Here $n$ indexes only the radial modes. The numbers $Q_n^{-2}$ are exactly the radial eigenvalues of $N_0$.

\noindent More generally, fix a spherical harmonic degree $\ell\ge0$. Let
$Q_{\ell n}$ be the positive roots, in increasing order starting at $n=0$, of
\[
 RQ\,j_\ell'(RQ)+(\ell+1)j_\ell(RQ)=0 .
\]
Thus $Q_{0n}=Q_n$, and $Q_{\ell n}^{-2}$ are the static eigenvalues in
degree $\ell$ (Remark~\ref{rem:radial-newtonian}). Put
$\alpha=R/(c_0\tau)$ and $h_\ell^{(2)}=j_\ell-i y_\ell$, where $j_\ell,y_\ell$
are the spherical Bessel functions of the first and second kinds.
For all sufficiently large $n$ there is a pole $\lambda_{\ell n}$ in this
sector tending to $i/\tau$ with
\[
 \operatorname{Re}\lambda_{\ell n}
 =-\frac{b}{c_0R\tau^4}\,w_\ell(\alpha)\,Q_{\ell n}^{-4}
      +O_\ell(Q_{\ell n}^{-6}),\qquad
 w_\ell(\alpha)=\frac{1}{\alpha^2|h_\ell^{(2)}(\alpha)|^2}.
\]
In particular $w_0=1$ and $w_1=\alpha^2/(1+\alpha^2)$.
The remainder estimate is for fixed $\ell$.
\end{proposition}
\begin{proof}
\noindent \emph{Radial modes.} Let $q^2=s-\lambda(s)^2/c_0^2$. Up to constants the regular interior solution is $\sin(qr)/r$, and the exterior solution is $e^{-\lambda r/c_0}/r$. Continuity of the field and its derivative at $R$ gives
\begin{equation}\label{eq:radial-disp}
 q\cot(qR)=-\lambda/c_0 .
\end{equation}
\noindent At zero exterior frequency the matching exterior field is $1/r$ and \eqref{eq:radial-disp} reduces to $\cot(qR)=0$, proving the assertion on $N_0$ by Lemma~\ref{lem:newtonform}.

\noindent For the dispersive problem, $\lambda$ is analytic in $q^{-2}$ at zero. Indeed, in the coordinate $w=1/s$ of Subsection~\ref{sec:body},
$q^{-2}=w/(1-w\Lambda(w)^2/c_0^2)$ has derivative one at $w=0$.
Denote the resulting branch by $\lambda=\Lambda_q(q^{-2})$. Put $t=Q_n^{-1}$ and $q=t^{-1}+td$. Since $\cot((n+\tfrac12)\pi+Rtd)=-\tan(Rtd)$, the scalar equation becomes
\[
 (1+t^2d)\frac{\tan(Rtd)}{t}
 =\frac1{c_0} \Lambda_q\!\left(\frac{t^2}{(1+t^2d)^2}\right).
\]
\noindent After removal of the singularity at $t=0$, the two sides are analytic and even in $t$. At $t=0$ the equation is $Rd=\lambda_*/c_0$, with nonzero derivative $R$ in $d$. The analytic implicit function theorem gives a unique root near $d=\lambda_*/(c_0R)$ and $d(t)=\lambda_*/(c_0R)+O(t^2)$. By matching, the root is an outgoing pole. Thus
\[
 s_n=q_n^2+\lambda_n^2/c_0^2
 =Q_n^2+A+O(Q_n^{-2}),\qquad A=\frac{2\lambda_*}{c_0R}+\frac{\lambda_*^2}{c_0^2},
\]
where $\lambda_n=\lambda_n^{\rm rad}$. Substituting $s_n^{-1}=Q_n^{-2}-AQ_n^{-4}+O(Q_n^{-6})$ in \eqref{eq:contrastcoord} gives
\[
 \lambda_n=\lambda_*-\frac{ib}{2\tau^3}Q_n^{-2}
 +\left(\frac{ibA}{2\tau^3}+\frac{3ib^2}{8\tau^5}\right)Q_n^{-4}
 +O(Q_n^{-6}).
\]
The real part of the coefficient at order $Q_n^{-4}$ is $-b/(c_0R\tau^4)$, as claimed. Now, since the leading detunings differ by a term of order $Q_n^{-3}$,
the imaginary parts are distinct for large $n$.

\noindent The derivative in $d$ of the matching equation remains nonzero at the implicit root. Since $\Lambda_q'(0)=-ib/(2\tau^3)\ne0$ and $\partial_d(q^{-2})=-2tq^{-3}\ne0$ for $t>0$, this is a simple zero in $\lambda$ of the radial matching determinant $q\cos(qR)+(\lambda/c_0)\sin(qR)$.
To obtain the algebraic multiplicity for the radial pencil, write $F(\lambda)v=f$ for radial $f$ and put $w=rN_\lambda v$.
Then $-w''-q^2w=rf$, $w(0)=0$ and $w'(R)+(\lambda/c_0)w(R)=0$. Variation of constants gives a holomorphic particular solution with zero initial data at $0$ plus a multiple of $\sin(qr)$, whose coefficient has the matching determinant as denominator. Thus $v=f-a(\lambda)w/r$ has at most a first-order singularity of rank one.
The radial kernel is nontrivial, so the singularity is not removable. Hence the radial inverse has a simple pole with rank-one residue.

\noindent\emph{Fixed spherical harmonic degree.}
Put $k(\lambda)=-i\lambda/c_0$, so $k(\lambda_*)R=\alpha$.
The regular interior and outgoing exterior radial factors in degree $\ell$
are $j_\ell(qr)$ and $h_\ell^{(2)}(k(\lambda)r)$, respectively, since
$e^{-ik(\lambda)r}=e^{-\lambda r/c_0}$. Set
\[
 Z_\ell(\lambda)=k(\lambda)
   \frac{(h_\ell^{(2)})'(k(\lambda)R)}{h_\ell^{(2)}(k(\lambda)R)} .
\]
The Wronskian $j_\ell y_\ell'-j_\ell' y_\ell=x^{-2}$ at $x>0$ rules out
a zero of $h_\ell^{(2)}$ at $\alpha$ and gives
\[
 \operatorname{Im}Z_\ell(\lambda_*)
 =-\frac{1}{c_0\tau}\frac{1}{\alpha^2|h_\ell^{(2)}(\alpha)|^2}.
\]

\noindent Write $Q=Q_{\ell n}$, $\xi=RQ$ and $x=qR=\xi+z/\xi$.
The static matching condition gives $\xi j_\ell'(\xi)=-(\ell+1)j_\ell(\xi)$.
Thus $j_\ell(\xi)\ne0$ by uniqueness for the Bessel equation. Define
\[
 U(z)=\frac{j_\ell(x)}{j_\ell(\xi)},\qquad
 V(z)=\frac{xj_\ell'(x)}{j_\ell(\xi)}.
\]
Then $(U(0),V(0))=(1,-\ell-1)$, and differentiation with respect to $z$
gives
\[
 U'=\frac{V}{\xi^2+z},\qquad
 V'=-\left(1+\frac{z}{\xi^2}\right)U+
       \frac{\ell(\ell+1)U-V}{\xi^2+z}.
\]
On each fixed disk in $z$ these coefficients are analytic in $\xi^{-2}$
near zero. At $\xi^{-2}=0$ the solution is $(1,-\ell-1-z)$.
By analytic dependence for this linear system,
$U=1+O_\ell(\xi^{-2})$ and $V=-\ell-1-z+O_\ell(\xi^{-2})$ uniformly there.

\noindent Matching pressure and normal derivative amounts to
$V-RZ_\ell(\lambda)U=0$. As in the radial case,
$\lambda=\Lambda_q(q^{-2})=\lambda_*+O_\ell(\xi^{-2})$, and
$q^{-2}=R^2\xi^{-2}(1+z/\xi^2)^{-2}$. The limiting equation has the simple
root $z_*=-\ell-1-RZ_\ell(\lambda_*)$. The implicit function theorem
therefore gives an outgoing root $z=z_*+O_\ell(\xi^{-2})$. Consequently
\[
 s=q^2+\lambda^2/c_0^2=Q^2+A_\ell+O_\ell(Q^{-2}),\qquad
 A_\ell=\frac{2z_*}{R^2}+\frac{\lambda_*^2}{c_0^2}.
\]
Inserting this expansion into \eqref{eq:contrastcoord} gives
\[
 \operatorname{Re}\lambda_{\ell n}
 =-\frac{b\,\operatorname{Im}A_\ell}{2\tau^3}Q^{-4}+O_\ell(Q^{-6})
 =\frac{b\,\operatorname{Im}Z_\ell(\lambda_*)}{R\tau^3}Q^{-4}
   +O_\ell(Q^{-6}).
\]
This proves the formula. The values of $w_0$ and $w_1$ follow from
$h_0^{(2)}(x)=i e^{-ix}/x$ and $h_1^{(2)}(x)=-e^{-ix}(1-i/x)/x$.
\end{proof}
\noindent In particular, even in a ball there is no single constant $C$
such that $-\operatorname{Re}\lambda_m^+\sim C\nu_m^2$ for the full list
in Theorem~\ref{thm:introbody}. Indeed, along a fixed degree the preceding
expansion of $s$ gives $s\sim Q_{\ell n}^2$, hence
$\nu_{m(\ell,n)}\sim Q_{\ell n}^{-2}$ by \eqref{eq:indexcomparison},
where $m(\ell,n)$ is the position of that pole in the full list.
The limits of $-\operatorname{Re}\lambda_m^+/\nu_m^2$ along degrees zero and one
are respectively $b/(c_0R\tau^4)$ and $b\alpha^2/(c_0R\tau^4(1+\alpha^2))$.

\noindent The radial matching equation \eqref{eq:radial-disp} also yields radial poles whose oscillation frequencies tend to infinity.

\begin{proposition}[Radial resonances at large frequency]\label{prop:radial-large}
\noindent Let $\Omega=B_R$ and keep $b,c_0,\tau>0$ fixed. Set $\beta=b/\tau^2$. For every sufficiently large integer $n$ there is a pair of conjugate radial resonances $\lambda_n^{\rm large,\pm}$ such that
\begin{equation}\label{eq:ball-large}
 \lambda_n^{\rm large,\pm}
 =-\frac{c_0}{R}\log\!\left(\frac{2\pi n}{R\sqrt\beta}\right)
   \ \pm\ i\frac{\pi c_0n}{R}
   +O\!\left(\frac{\log n}{n}\right),
 \qquad n\to\infty.
\end{equation}
\noindent These poles are simple in the radial problem and, again, possible coincidences with poles from other angular sectors are not addressed here. The index $n$ numbers this radial family and is distinct from the index in the full Newtonian
counting law.
\end{proposition}

\begin{proof}
\noindent Put $k=i\lambda/c_0$ and
\[
 V(k)=a(-ic_0k)
     =\frac{bc_0^2k^2}{\tau^2c_0^2k^2-1}
     =\beta+O(k^{-2}).
\]
For large $k$ near the positive real axis, choose the analytic branch
\[
 p(k)=\sqrt{k^2-V(k)}
     =k-\frac{\beta}{2k}+O(k^{-3}).
\]
The matching equation \eqref{eq:radial-disp} becomes
$p(k)\cot(p(k)R)=ik$. Since $k^2-p(k)^2=V(k)$, it is equivalent, in the neighborhoods considered below, to
\begin{equation}\label{eq:radial-exp}
 e^{2ip(k)R}=\frac{(p(k)+k)^2}{V(k)}.
\end{equation}

\noindent Write
\[
 K_n=\frac{\pi n}{R},\qquad
 \zeta_n=K_n-\frac{i}{R}\log\!\left(\frac{2K_n}{\sqrt\beta}\right).
\]
On $|k-\zeta_n|\le1$, the functions $p$, $V$ and $p+k$ are analytic and nonzero for all sufficiently large $n$. The quotient on the right of \eqref{eq:radial-exp} has argument $O(\log n/n)$. Choose its logarithm continuously from large positive real $k$ and put
\[
 h_n(k)=p(k)-K_n+\frac{i}{2R}
          \operatorname{Log}\!\left(\frac{(p(k)+k)^2}{V(k)}\right).
\]
Uniformly on these disks,
\[
 \operatorname{Log}\!\left(\frac{(p(k)+k)^2}{V(k)}\right)
   =2\operatorname{Log}\!\left(\frac{2k}{\sqrt\beta}\right)+O(n^{-2}),
 \qquad h_n'(k)=1+O(n^{-1}).
\]
Consequently $h_n(\zeta_n)=O(\log n/n)$. Fix $C>0$ sufficiently large. On the circle $|k-\zeta_n|=C\log n/n$, the derivative estimate and the bound at the center give
\[
 |h_n(k)-(k-\zeta_n)|<|k-\zeta_n|
\]
for all sufficiently large $n$. Rouch\'e's theorem gives exactly one zero $k_n$ in this circle, counted with multiplicity. In particular,
\[
 k_n=\zeta_n+O(\log n/n).
\]
On the shrinking disk $|k-\zeta_n|\le C\log n/n$, we have $h_n(k)=o(1)$, so \eqref{eq:radial-exp} is equivalent
to $h_n(k)=0$. The radial matching determinant is
\[
 p(k)\cos(p(k)R)-ik\sin(p(k)R)
 =\frac{p(k)-k}{2}e^{-ip(k)R}
   \left(e^{2ip(k)R}-\frac{(p(k)+k)^2}{V(k)}\right).
\]
Its prefactor is nonzero there. Thus the root is simple in the radial
problem and defines an outgoing resonance
$\lambda_n^{\rm large,-}=-ic_0k_n$. Complex conjugation gives
$\lambda_n^{\rm large,+}$ and proves \eqref{eq:ball-large}.
\end{proof}

\noindent Theorem~\ref{thm:body} concerns the families near the material
frequencies, not the global distribution illustrated by
Proposition~\ref{prop:radial-large}.

\subsection{Obstruction of uniform exponential decay of the interior pressure}\label{sec:obstruction}
\noindent Assume $b>0$ and $\Omega^e$ connected. For $f\in L^2(\Omega)$,
let $P_f$ be the unforced pressure with initial state
$(0,c_0^2\1_\Omega f,0,0)$ and put $K(t)f=P_f(t)|_\Omega$.
\emph{There are no constants $C,\delta>0$ for which}
\[
 \|P_f(t)\|_{L^2(\Omega)}\le C e^{-\delta t}\|f\|_{L^2(\Omega)}
 \qquad\text{for all }t\ge0\text{ and all } f\in L^2(\Omega).
\]
Indeed, energy conservation and $\dot H^1(\R^3)\hookrightarrow L^2(\Omega)$
give $\sup_{t\ge0}\|K(t)\|<\infty$. For $\operatorname{Re}\lambda>0$,
the initial velocity contributes the source $\1_\Omega f$ in the transformed
pressure equation. Thus the Laplace transform satisfies
\[
 \widehat K(\lambda)=(I+a(\lambda)N_\lambda)^{-1}N_\lambda,\qquad
 a(\lambda)\widehat K(\lambda)=I-(I+a(\lambda)N_\lambda)^{-1}.
\]
At each pole $\lambda_m^+$ of Theorem~\ref{thm:body}, the factor
$a(\lambda_m^+)$ is finite and nonzero. The second identity shows that
$\widehat K$ has a pole there as well. The proposed estimate would make
$\widehat K$ holomorphic on $\operatorname{Re}\lambda>-\delta$, yet this
half-plane contains all sufficiently large members of the sequence since
$\operatorname{Re}\lambda_m^+\to0$. This contradiction forbids a
uniform exponential rate for this family of initial velocities.

\section{Resonant pressure after the sources stop}\label{sec:rescontrol}

\noindent For the free model, i.e.\ $b=0$, once the excitation $q$ stops at time $T$, the generated pressure vanishes in any given bounded observation region after a finite time determined by Huygens' principle. In the presence of a dispersive inclusion, $b>0$, the internal oscillators can continue to generate pressure after the sources have stopped.

\noindent We now consider the unforced evolution from the reachable state $\Lc_Tq$.
A simple pole $\lambda_p$ contributes to the pressure precisely when its
residue amplitude $r_p(q)$ is nonzero. Its lifetime is $1/\gamma_p$, with
$\gamma_p=-\operatorname{Re}\lambda_p$. We compute the amplitudes from the
terminal data and estimate the cost of prescribing them. For a ball with one exterior point source,
Theorem~\ref{thm:cb-persistence} shows that every nonzero $q$ excites
poles of arbitrarily small width. For each such history, the total interior pressure
admits no exponential decay bound of positive rate.

\subsection{From the terminal state to resonance amplitudes}
\noindent Extend $q\in L^2(0,T)^M$ by zero after $T$, and write
$Z_T=\Lc_Tq=(P_0,P_1,u_0,u_1)$. In the shifted time $s=t-T$, the fields $V(s)=P(T+s)$ and $W(s)=u(T+s)$ solve
\begin{equation}\label{eq:cb-restarted}
\begin{aligned}
 c_0^{-2}V_{ss}-\Delta V+\beta\1_\Omega(V-W)&=0,&
 \tau^2W_{ss}+W&=V|_\Omega,\\
 (V,V_s,W,W_s)(0)&=(P_0,P_1,u_0,u_1),&&\beta=b/\tau^2.
\end{aligned}
\end{equation}
The oscillator displacement $u_0$ and velocity $u_1$ at switch-off time $T$ appear explicitly as a source in the following pressure equation.
\begin{equation}\label{eq:cb-restarted-memory}
\begin{aligned}
 c_0^{-2}V_{ss}-\Delta V+\beta\1_\Omega V
 -\beta\1_\Omega\int_0^s\tau^{-1}\sin((s-r)/\tau)V(r)\dd r\\
 =\beta\1_\Omega\big(u_0\cos(s/\tau)+\tau u_1\sin(s/\tau)\big).
\end{aligned}
\end{equation}
Proposition~\ref{prop:group-growth} justifies the Laplace transforms for
$\operatorname{Re}\lambda>0$. Transforming \eqref{eq:cb-restarted} and
eliminating $\widehat W$ gives
\begin{equation}\label{eq:cb-terminal-helmholtz}
\begin{aligned}
 (-\Delta+c_0^{-2}\lambda^2+a(\lambda)\1_\Omega)\widehat V
   &=f_T(\lambda;Z_T),\\
 f_T(\lambda;Z)&=c_0^{-2}(\lambda P_0+P_1)
       +\frac{b\1_\Omega}{1+\tau^2\lambda^2}(\lambda u_0+u_1).
\end{aligned}
\end{equation}
Thus both the acoustic and oscillator data enter the outgoing pressure.

\noindent Finite propagation places the acoustic components of every reachable state in the fixed compact set
\[
 K_T=\bigcup_{j=1}^M\overline B(z_j,c_0T)
       \cup\{x:\dist(x,\Omega)\le c_0T\}.
\]
Let $\X_{K_T}\subset\X$ consist of states with both acoustic components supported in $K_T$, with the second support understood distributionally.
For $\mathcal D_\tau=\C\setminus\{i/\tau,-i/\tau\}$ define
\begin{equation}\label{eq:cb-terminal-rhs}
 H_T(\lambda;Z)=\big(G_\lambda*f_T(\lambda;Z)\big)|_\Omega,
       \qquad Z\in\X_{K_T},\quad\lambda\in\mathcal D_\tau.
\end{equation}
This is holomorphic with values in $L^2(\Omega)$, and for every compact
$L\subset\mathcal D_\tau$,
\begin{equation}\label{eq:cb-terminal-source-bound}
 \sup_{\lambda\in L}\|H_T(\lambda;Z)\|_{L^2(\Omega)}
       \le C_{L,T}\|Z\|_\X.
\end{equation}
Indeed, after multiplication by a fixed cutoff, a supported $H^{-1}$ distribution is a sum of supported $L^2$ functions and their first derivatives, with controlled norms. On bounded difference sets, $G_\lambda$ and $\nabla G_\lambda$ have integrable singularities $|x|^{-1}$ and $|x|^{-2}$, uniformly on compact parameter sets. Young's
inequality gives the bound and holomorphy; Cauchy's formula gives the corresponding derivative bounds. Consequently,
\begin{equation}\label{eq:cb-terminal-LS}
 \mathcal P_T(\lambda):=\widehat V(\lambda)|_\Omega
     =F(\lambda)^{-1}H_T(\lambda;Z_T),
       \qquad F(\lambda)=I+a(\lambda)N_\lambda,
\end{equation}
first for $\operatorname{Re}\lambda>0$ and then meromorphically on $\mathcal D_\tau$. The continuation is local in space; in particular it need not take values in $\X$.

\noindent We use complex controls and inner products linear in the first argument. Set $g_j(\lambda)=G_\lambda(\cdot-z_j)|_\Omega$ and $h_q(\lambda)=\sum_jg_j(\lambda)\widehat q_j(\lambda)$, where $\widehat q_j(\lambda)=\int_0^T e^{-\lambda t}q_j(t)\dd t$. An algebraically simple characteristic value satisfies
\begin{equation}\label{eq:cb-simple}
 \ker F(\lambda_p)=\operatorname{span}\{\phi_p\},\quad
 \ker F(\lambda_p)^*=\operatorname{span}\{\psi_p\},\quad
 d_p=(F'(\lambda_p)\phi_p,\psi_p)\ne0,
\end{equation}
with $\|\phi_p\|_{L^2(\Omega)}=1$. At this fixed pole put
$\mu_p=-1/a(\lambda_p)$. The kernel equations in \eqref{eq:cb-simple} give
\[
 N_{\lambda_p}\phi_p=\mu_p\phi_p,\qquad
 N_{\lambda_p}^*\psi_p=\overline{\mu_p}\,\psi_p .
\]
Thus $\phi_p$ and $\psi_p$ are right and adjoint eigenfunctions of the
compact operator at the fixed frequency $\lambda_p$. The functional
$h\mapsto(h,\psi_p)$ annihilates $\operatorname{Ran}F(\lambda_p)$.
 Since $G_\lambda(x-y)=G_\lambda(y-x)$,
$N_\lambda^*v=\overline{N_\lambda\overline v}$, so we may choose $\psi_p=\overline{\phi_p}$.

\begin{proposition}[Pressure residues before and after the time shift]
\label{prop:cb-residue}
\noindent For a pole satisfying \eqref{eq:cb-simple}, set
\begin{equation}\label{eq:cb-coupling}
 \kappa_{pj}=\frac{(g_j(\lambda_p),\psi_p)}{d_p},\qquad
 A_p(q)=\sum_j\kappa_{pj}\widehat q_j(\lambda_p).
\end{equation}
For the pressure transform taken from $t=0$, the interior residue is
$\operatorname*{Res}_{\lambda=\lambda_p}\widehat P(\lambda)|_\Omega
=\phi_p A_p(q)$. Measuring time from $T$ multiplies this amplitude by
$e^{\lambda_pT}$. Thus $r_p(q)=e^{\lambda_pT}A_p(q)$ and
\begin{equation}\label{eq:cb-future}
 \operatorname*{Res}_{\lambda=\lambda_p}\mathcal P_T(\lambda)
   =\phi_p r_p(q),\qquad
 r_p(q)=\sum_j\kappa_{pj}\int_0^T e^{\lambda_p(T-t)}q_j(t)\dd t.
\end{equation}
Equivalently,
\begin{equation}\label{eq:cb-terminal-amplitude}
 r_p(q)=\mathfrak r_p(\Lc_Tq),\qquad
 \mathfrak r_p(Z)=\frac{(H_T(\lambda_p;Z),\psi_p)}{d_p},
       \quad Z\in\X_{K_T}.
\end{equation}
In particular, this amplitude is a bounded functional of the full reachable terminal state.
\end{proposition}

\begin{proof}
\noindent A Fredholm block reduction at \eqref{eq:cb-simple} gives a scalar simple zero. Comparing the constant term in $FF^{-1}=I$ yields
\begin{equation}\label{eq:cb-rankone}
 \operatorname*{Res}_{\lambda=\lambda_p}F(\lambda)^{-1}f
       =\phi_p\frac{(f,\psi_p)}{d_p}.
\end{equation}
This and \eqref{eq:cb-terminal-LS} prove
\eqref{eq:cb-terminal-amplitude}. To identify the same functional from the source histories, the finite-time integral
$E_T(\lambda)=\int_0^T e^{-\lambda t}P(t)|_\Omega\dd t$ is entire, and time translation gives
\begin{align}
 \mathcal P_T&=e^{\lambda T}(F^{-1}h_q-E_T),
       \label{eq:cb-future-transform}\\
 H_T(\lambda;\Lc_Tq)&=e^{\lambda T}(h_q-FE_T).
       \label{eq:cb-source-terminal-identity}
\end{align}
By \eqref{eq:cb-rankone}, the residue of $F^{-1}h_q$ is
$\phi_p(h_q(\lambda_p),\psi_p)/d_p=\phi_pA_p(q)$.
The entire function $E_T$ contributes zero residue to
\eqref{eq:cb-future-transform}, proving \eqref{eq:cb-future}.
Boundedness in \eqref{eq:cb-terminal-amplitude} follows from
\eqref{eq:cb-terminal-source-bound}.

\end{proof}

\begin{proposition}[Excitation, observation and lifetime of a simple resonance]
\label{prop:cb-reciprocity}
\noindent Assume \eqref{eq:cb-simple}, take $\psi_p=\overline{\phi_p}$ and define the
outgoing extension of the interior mode by
\begin{equation}\label{eq:cb-mode-extension}
 U_p(x)=-a(\lambda_p)\int_\Omega G_{\lambda_p}(x-y)\phi_p(y)\dd y .
\end{equation}
Then $U_p|_\Omega=\phi_p$, and the following identities hold.
\begin{enumerate}[label=\textup{(\roman*)},leftmargin=2.2em]
\item \textup{Excitation.} Exchanging the source and observation points
in the free Green function gives
\[
 (g_j(\lambda_p),\psi_p)
 =\int_\Omega G_{\lambda_p}(y-z_j)\phi_p(y)\dd y
 =\int_\Omega G_{\lambda_p}(z_j-y)\phi_p(y)\dd y .
\]
Comparing with \eqref{eq:cb-mode-extension} at $x=z_j$ gives the source coupling
\begin{equation}\label{eq:cb-reciprocity}
 \kappa_{pj}=-\frac{U_p(z_j)}{a(\lambda_p)d_p}.
\end{equation}
The pole is accessible to the array precisely when $U_p(z_j)\ne0$ for
some $j$. For any terminal state $Z=(P_0,P_1,u_0,u_1)\in\X_{K_T}$,
the same symmetry gives
\begin{equation}\label{eq:cb-terminal-reciprocity}
\begin{aligned}
 \mathfrak r_p(Z)=-\frac{1}{a(\lambda_p)d_p}\bigg[&c_0^{-2}
   \left(\lambda_p\!\int_{\R^3}P_0U_p\dd x
                       +\langle P_1,U_p\rangle_{\rm bil}\right)\\
 &+\frac{b}{1+\tau^2\lambda_p^2}
       \int_\Omega(\lambda_pu_0+u_1)\phi_p\dd x\bigg].
\end{aligned}
\end{equation}
\item \textup{Observation.} At an exterior receiver $x\notin\{z_1,\ldots,z_M\}$
the pressure residues for the two choices of time origin are
\begin{align}
 \operatorname*{Res}_{\lambda=\lambda_p}\widehat P(x,\lambda)
   &=U_p(x)A_p(q),\label{eq:cb-receiver}\\
 \operatorname*{Res}_{\lambda=\lambda_p}\widehat V(x,\lambda)
   &=U_p(x)r_p(q).\label{eq:cb-future-receiver}
\end{align}
Thus an excited pole is visible at this receiver precisely when $U_p(x)\ne0$.
The residue of the future transform of $(V,V_s,W,W_s)$, locally in the
acoustic variables, is
\begin{equation}\label{eq:cb-augmented-residue}
 r_p(q)\left(U_p,\lambda_pU_p,
          \frac{\phi_p}{1+\tau^2\lambda_p^2},
          \frac{\lambda_p\phi_p}{1+\tau^2\lambda_p^2}\right).
\end{equation}
\item \textup{Lifetime.} Let $\mathcal C_p$ be a positively oriented contour
enclosing only $\lambda_p$, with its interior in $\mathcal D_\tau$. For $s\ge0$,
\begin{equation}\label{eq:cb-temporal-contribution}
 \mathcal V_p(s):=\frac{1}{2\pi i}\int_{\mathcal C_p}
       e^{\lambda s}\mathcal P_T(\lambda)\dd\lambda
       =r_p(q)\phi_pe^{\lambda_ps}.
\end{equation}
Hence $\|\mathcal V_p(s)\|_{L^2(\Omega)}=|r_p(q)|e^{-\gamma_ps}$.
Here $\gamma_p=-\operatorname{Re}\lambda_p>0$. For an excited pole,
$1/\gamma_p$ is the time for this amplitude to fall by a factor of $e$. For a real pressure one combines conjugate residues.
\end{enumerate}
\end{proposition}
\begin{proof}
\noindent The kernel equation $F(\lambda_p)\phi_p=0$ gives $U_p|_\Omega=\phi_p$.
To obtain \eqref{eq:cb-terminal-reciprocity}, first take smooth compactly
supported $f$. Fubini's theorem and kernel symmetry give
\[
 ((G_{\lambda_p}*f)|_\Omega,\overline{\phi_p})
 =\int_{\R^3} f(y)\int_\Omega G_{\lambda_p}(y-x)\phi_p(x)\dd x\dd y
 =-a(\lambda_p)^{-1}\int_{\R^3} f U_p .
\]
The identity extends to compactly supported $H^{-1}$ data by approximation.
In the bilinear distributional pairing one uses $\chi U_p\in H^1$, with
$\chi\in C_c^\infty$ equal to one near $K_T$. The support of the data
makes the value independent of $\chi$. Substituting $f_T(\lambda_p;Z)$
from \eqref{eq:cb-terminal-helmholtz} proves the formula. A fixed cutoff
in both acoustic terms gives a bounded extension to $\X$.

\noindent For \textup{(ii)}, the free incident transform is entire at each exterior
receiver away from the sources. The scattered transform there is
$-a(\lambda)\int_\Omega G_\lambda(x-y)\widehat P(y,\lambda)\dd y$.
Taking the residue gives \eqref{eq:cb-receiver}, and shifting the time origin
gives \eqref{eq:cb-future-receiver}. The transformed oscillator equation in
\eqref{eq:cb-restarted} divides the pressure residue by $1+\tau^2\lambda_p^2$.
Time differentiation multiplies each residue by $\lambda_p$, since the
initial-data terms are holomorphic there. This proves \eqref{eq:cb-augmented-residue}.
Part \textup{(iii)} follows from the residue theorem and $\|\phi_p\|_{L^2(\Omega)}=1$.
\end{proof}

\noindent Other contributions can interfere with \eqref{eq:cb-temporal-contribution}
in the total pressure. The decay obstruction in Theorem~\ref{thm:cb-persistence}
uses only the pole of its transform. By Hahn--Banach and the complexification
of the pairing in Subsection~\ref{sec:dual}, $\mathfrak r_p|_{\Rc_T}$ has a
representative $\Psi_p\in\Hc$ with
$\Gamma_T\Psi_p=\overline{\kappa_p}e^{\overline{\lambda_p}(T-t)}$
as a trace by transposition.

\subsection{Excitation strength and resonance lifetime}
\noindent The prescription of finitely many resonance amplitudes through \eqref{eq:intro-residue-moment} leads to a finite-dimensional moment problem. For the use of moment methods in the controllability of distributed systems with persistent memory, we refer to Pandolfi~\cite{Pan14}.

\begin{theorem}[Prescribing finitely many resonance amplitudes]
\label{thm:cb-finite}
\noindent Let $\lambda_1,\ldots,\lambda_K$ be distinct accessible algebraically simple poles. For every $T>0$ and $r\in\C^K$ there is a control $q\in L^2(0,T)^M$ with $(r_1(q),\ldots,r_K(q))=r$. Define the Hermitian Gram matrix
\begin{equation}\label{eq:cb-gram}
 (G_T)_{p\ell}=\left(\sum_j\kappa_{pj}\overline{\kappa_{\ell j}}\right)
     \int_0^T e^{(\lambda_p+\overline{\lambda_\ell})s}\dd s.
\end{equation}
It is positive definite, and the unique minimum-norm control is
\begin{equation}\label{eq:cb-optimal}
 q_j^{\min}(t)=\sum_{p=1}^K(G_T^{-1}r)_p\overline{\kappa_{pj}}
                  e^{\overline{\lambda_p}(T-t)},\qquad
 \|q^{\min}\|_{L^2(0,T)^M}^2=r^*G_T^{-1}r.
\end{equation}
\end{theorem}

\begin{proof}
\noindent Set $h_p(t)=\overline{\kappa_p}e^{\overline{\lambda_p}(T-t)}$. If
$\sum_pc_ph_p=0$, independence of distinct exponentials in each component
gives $c_p\overline{\kappa_{pj}}=0$ for every $p,j$. Each pole is accessible,
so all $c_p=0$. The moment map $M_Tq=((q,h_p))_{p=1}^K$ therefore has
positive definite Gram matrix $G_T=M_TM_T^*$, with entries
$(G_T)_{p\ell}=(h_\ell,h_p)$. The solution
$M_T^*G_T^{-1}r$ is orthogonal to $\ker M_T$ and gives \eqref{eq:cb-optimal}.

\end{proof}

\noindent For conjugate pairs of poles, choose conjugate modes and amplitudes
(and real data at real poles). Uniqueness then gives a real minimizing
control. Every $T>0$ suffices for prescribing future residues because waves
emitted before $T$ may reach the inclusion later.

\noindent For one complex pole with $\gamma_p=-\operatorname{Re}\lambda_p>0$,
\eqref{eq:cb-optimal} reduces to
\begin{equation}\label{eq:cb-width-cost}
 \|q^{\min}\|_{L^2(0,T)^M}^2
   =\frac{|r|^2}{\|\kappa_p\|^2}
                 \frac{2\gamma_p}{1-e^{-2\gamma_pT}}.
\end{equation}
Equivalently, the largest amplitude of this contribution under a unit excitation budget is
\begin{equation}\label{eq:cb-budget-envelope}
 \sup_{\|q\|_{L^2(0,T)^M}\le1}\|\mathcal V_p(s)\|_{L^2(\Omega)}
 =\|\kappa_p\|
   \left(\frac{1-e^{-2\gamma_pT}}{2\gamma_p}\right)^{1/2}
       e^{-\gamma_ps}.
\end{equation}
At fixed $T$, the maximum initial amplitude under a unit control budget is
asymptotic to $\|\kappa_p\|\sqrt T$ as $\gamma_pT\to0$. The lifetime is
$1/\gamma_p$ even when weak source coupling makes that amplitude small.

\begin{proposition}[Coupling and excitation cost of a radial mode]\label{prop:cb-radial-coupling}
\noindent Let $\Omega=B_R$, let $\lambda_n=\lambda_n^{\rm rad}$ be the poles of Proposition~\ref{prop:radial}, and fix exterior sources $z_1,\ldots,z_M$.
Put $\rho_j=|z_j|$, $S_z=(\sum_{j=1}^M\rho_j^{-2})^{1/2}$, and
$\gamma_n=-\operatorname{Re}\lambda_n$. With the radial interior modes normalized in $L^2(B_R)$, the coupling
vector in \eqref{eq:cb-coupling} satisfies
\begin{equation}\label{eq:cb-radial-coupling-size}
 \|\kappa_n\|
  =\frac{bS_z}{2\tau^3\sqrt{2\pi R}}Q_n^{-4}(1+o(1)),
 \qquad
 \frac{\|\kappa_n\|}{\gamma_n}
   \longrightarrow \frac{c_0\tau\sqrt R}{2\sqrt{2\pi}}S_z.
\end{equation}
For every fixed $T>0$, the least norm of a complex control prescribing one unit radial pressure residue, without constraints on the other residues, therefore satisfies
\begin{equation}\label{eq:cb-radial-single-cost}
 \inf_{r_n(q)=1}\|q\|_{L^2(0,T)^M}
   =\frac{2\tau^3\sqrt{2\pi R}}{bS_z\sqrt T}
                   Q_n^4(1+o(1)).
\end{equation}
\end{proposition}
\noindent We emphasize here that the statements above concern the radial projection and do not require simplicity in the full angular space.
\begin{proof}
\noindent Write $s_n=-a(\lambda_n)$ and choose the interior wave number from the proof of Proposition~\ref{prop:radial}, so that
\[
 q_n=Q_n+\frac{\lambda_*}{c_0RQ_n}+O(Q_n^{-3}),\qquad
 s_n=Q_n^2+O(1),\qquad \lambda_*=i/\tau.
\]
Choose the phase of the normalized mode by setting
\[
 \phi_n(r)=A_n\frac{\sin(q_nr)}r,\qquad
 A_n=\left(4\pi\int_0^R|\sin(q_nr)|^2\dd r\right)^{-1/2}>0.
\]
Since $q_n-Q_n=O(Q_n^{-1})$ and $Q_nR=(n+\tfrac12)\pi$,
\[
 A_n\longrightarrow(2\pi R)^{-1/2},\qquad
 B_n:=\int_{B_R}\phi_n^2\dd x\longrightarrow1.
\]
Moreover, $\phi_n$ differs in $L^2(B_R)$ by $o(1)$ from
$(2\pi R)^{-1/2}\sin(Q_nr)/r$. These latter functions form an
orthonormal sequence in the radial subspace, so $\phi_n\rightharpoonup0$. The kernel of $N'_\lambda$ is
$-e^{-\lambda|x-y|/c_0}/(4\pi c_0)$; on the bounded set $B_R\times B_R$ it is square integrable, and $N'_{\lambda_n}\to N'_{\lambda_*}$ in operator norm. Compactness therefore gives
\[
 (N'_{\lambda_n}\phi_n,\overline{\phi_n})=o(1).
\]
Choose $\psi_n=\overline{\phi_n}$ in \eqref{eq:cb-simple}. Since
$N_{\lambda_n}\phi_n=s_n^{-1}\phi_n$ and
$a'(\lambda_n)=2s_n^2/(b\lambda_n^3)$, it follows that
\begin{equation}\label{eq:cb-radial-residue-denominator}
 \frac{d_n}{s_n}
 =\frac{2B_n}{b\lambda_n^3}
       -(N'_{\lambda_n}\phi_n,\overline{\phi_n})
 \longrightarrow\frac{2i\tau^3}{b}.
\end{equation}
Matching at $r=R$ gives, for every $\rho>R$,
\[
 U_n(\rho)=\frac{A_n\sin(q_nR)}\rho
                       e^{-\lambda_n(\rho-R)/c_0}.
\]
Here $\sin(q_nR)=(-1)^n(1+O(Q_n^{-2}))$. Consequently reciprocity \eqref{eq:cb-reciprocity}, with $a(\lambda_n)=-s_n$, yields the more precise phase-dependent formula
\begin{equation}\label{eq:cb-radial-coupling-phase}
 \kappa_{nj}
 =(-1)^n\frac{-ib}{2\tau^3\sqrt{2\pi R}\,\rho_j}
       e^{-i(\rho_j-R)/(c_0\tau)}Q_n^{-4}(1+o(1)).
\end{equation}
Equivalently, the exact matching formula gives
\[
 \kappa_{nj}=\eta_n\rho_j^{-1}e^{-\lambda_n(\rho_j-R)/c_0},
 \qquad \eta_n=\frac{A_n\sin(q_nR)}{s_nd_n},
 \qquad |\eta_n|\sim\frac{b}{2\tau^3\sqrt{2\pi R}}Q_n^{-4}.
\]
Taking the Euclidean norm and using \eqref{eq:ball-width} proves
\eqref{eq:cb-radial-coupling-size}. Finally, \eqref{eq:cb-width-cost}
and $\gamma_nT\to0$ give
\[
 \inf_{r_n(q)=1}\|q\|_{L^2(0,T)^M}
 =\frac{1+o(1)}{\|\kappa_n\|\sqrt T},
\]
which is \eqref{eq:cb-radial-single-cost}.
\end{proof}

\noindent For fixed $T$, both the radial lifetime and the minimum norm needed for one
unit of pressure residue grow like $Q_n^4$.

\begin{proposition}[Source arrays at a first-order pole]
\noindent Suppose $F^{-1}$ has a pole of order one at $\lambda_p$ with residue $R_p$,
not necessarily of rank one. Then
\begin{equation}\label{eq:cb-multiple-array}
 \left\{\operatorname*{Res}_{\lambda=\lambda_p}\mathcal P_T(\lambda):q\right\}
          =\operatorname{span}\{R_pg_j(\lambda_p):1\le j\le M\}.
\end{equation}
In particular, full synthesis in $\ker F(\lambda_p)$ is possible if and only if these vectors span it; it is impossible when $\dim\ker F(\lambda_p)>M$.
\end{proposition}
\begin{proof}
\noindent The time-translation identity \eqref{eq:cb-future-transform} gives the future residue $e^{\lambda_pT}R_ph_q(\lambda_p)$.
Each scalar $\widehat q_j(\lambda_p)$ can be prescribed independently, which proves this identity. Moreover $\Ran R_p=\ker F(\lambda_p)$: one inclusion follows from $F(\lambda_p)R_p=0$, and the constant term of $F^{-1}F=I$ gives $R_pF'(\lambda_p)u=u$ on the kernel. The rank criterion follows.
\end{proof}

\noindent For the large-frequency radial family of
Proposition~\ref{prop:radial-large}, use the radial projection. Its poles are simple in that sector and accessible from every exterior source: their exterior modes are nonzero multiples of $e^{-\lambda_n r/c_0}/r$. The widths
$\gamma_n\sim(c_0/R)\log n$ and \eqref{eq:cb-width-cost} show that, for fixed $T$, the minimum squared norm for one unit normalized amplitude is asymptotic to $(2c_0/R)\log n$. For the unnormalized amplitude one must also retain $\|\kappa_n\|^{-2}$.

\subsection{Selective excitation of accumulating resonances}
\noindent To separate the temporal cost from the size of the source coupling, set $b_p=\kappa_p/\|\kappa_p\|$ and
$\widetilde r_p=r_p/\|\kappa_p\|$; let $\widetilde G_T$ be the Gram matrix of $\overline{b_p}e^{\overline{\lambda_p}(T-t)}$.

\begin{proposition}[Cost of resolving a cluster]\label{prop:cb-cluster}
\noindent Fix an integer $J\ge1$ and $K=MJ+1$. Suppose $K$ distinct accessible simple poles
satisfy $|\lambda_p-\lambda_*|\le\delta$, where $\lambda_*=i/\tau$. Then
\begin{equation}\label{eq:cb-cluster-small}
 \lambda_{\min}(\widetilde G_T)
       \le\frac{K\delta^{2J}T^{2J+1}}{(J!)^2(2J+1)}.
\end{equation}
Consequently, some unit normalized target $\widetilde r\in\C^K$ requires every synthesizing control to satisfy
\begin{equation}\label{eq:cb-cluster-cost}
 \|q\|_{L^2(0,T)^M}\ge
       \frac{J!\sqrt{2J+1}}{\sqrt K\,\delta^JT^{J+1/2}}.
\end{equation}
\end{proposition}

\begin{proof}
\noindent Write $\Delta_p=\lambda_p-\lambda_*$. The $K$ vectors
$(\overline b_p,\overline\Delta_p\overline b_p,\ldots,
\overline\Delta_p^{J-1}\overline b_p)$ in $\C^{MJ}$ have a dependence with coefficients $c_p$ satisfying $\sum|c_p|^2=1$. The first $J$ Taylor terms of $\sum_pc_p\overline b_pe^{\overline{\lambda_p}s}$ therefore
cancel. The segment between $\lambda_*$ and $\lambda_p$ is in the closed left half-plane, so the integral remainder is bounded by $|\Delta_p|^Js^J/J!$. Cauchy--Schwarz and integration on $(0,T)$ give \eqref{eq:cb-cluster-small}. Choosing a unit eigenvector for the smallest
Gram eigenvalue in \eqref{eq:cb-optimal} gives
\eqref{eq:cb-cluster-cost}.
\end{proof}

\noindent For fixed $b$, any block of $K=MJ+1$ accessible simple poles with indices at least $m$ in the accumulating enumeration has $\delta=O(m^{-2/3})$.
For each such block there is a unit normalized target whose control cost satisfies
\begin{equation}\label{eq:cb-index-cost}
 \|q\|_{L^2(0,T)^M}\ge c_{J,T}m^{2J/3}\qquad(m\to\infty).
\end{equation}
Separately, choose $K$ fixed distinct algebraically simple nonzero eigenvalues of $N_{i/\tau}$, and assume the corresponding branches are accessible for all sufficiently small $b>0$. They have $\delta=O(b)$
as $b\downarrow0$, so suitable unit normalized targets require
\begin{equation}\label{eq:cb-smallcoupling-cost}
 \|q\|_{L^2(0,T)^M}\ge c_{J,T}b^{-J}\qquad(b\downarrow0).
\end{equation}
The constants are uniform in $m$ or $b$, respectively, for the fixed data.
The lower bounds concern the most expensive unit targets for the selected
residues. They are compatible with Theorem~\ref{thm:main}, where a large
control norm entails a large full terminal state.

\noindent The segment estimate in Proposition~\ref{prop:cb-cluster} also holds
for any centre $\lambda_c$ in the closed left half-plane. For consecutive
radial poles the mutual spacing is smaller than the distance to $i/\tau$.
Using that spacing gives matching upper and lower bounds.

\begin{theorem}[Sharp costs for consecutive radial resonances]
\label{thm:cb-radial-sharp}
\noindent Let $\Omega=B_R$, fix $b,c_0,\tau,R,T>0$ and a finite array of
$M\ge1$ exterior point sources, and let $J\ge0$ be fixed. For the $J+1$ consecutive radial poles $\lambda_{n+j}^{\rm rad}$,
$0\le j\le J$, write $G_{n,T}$ and $\widetilde G_{n,T}$ for the physical and normalized amplitude Gram matrices, respectively. If their eigenvalues are arranged in decreasing order and indexed by $j=0,\ldots,J$, then
\begin{equation}\label{eq:cb-radial-gram-scales}
 \lambda_j(\widetilde G_{n,T})\asymp Q_n^{-6j},\qquad
 \lambda_j(G_{n,T})\asymp Q_n^{-8-6j}.
\end{equation}
All constants are independent of $n$; the number of poles, sources, source locations and control time are fixed. In particular, if $\mathcal C_{n,T}^{\rm norm}$ and $\mathcal C_{n,T}^{\rm phys}$ denote the largest minimum control norms over unit Euclidean targets in the
respective amplitude coordinates, then
\begin{equation}\label{eq:cb-radial-sharp-cost}
 \mathcal C_{n,T}^{\rm norm}\asymp Q_n^{3J},\qquad
 \mathcal C_{n,T}^{\rm phys}\asymp Q_n^{4+3J}.
\end{equation}
These assertions concern complex controls and radial projected residues. They use simplicity only in the radial subspace and allow coincidences with nonradial poles.
\end{theorem}

\begin{proof}
\noindent Write $\lambda_n=\lambda_n^{\rm rad}$ and
$\alpha=b\pi/(\tau^3R)>0$. The expansion in the proof of
Proposition~\ref{prop:radial} gives, for each fixed $j$,
\begin{equation}\label{eq:cb-radial-neighbour-spacing}
 \lambda_{n+j}-\lambda_n
       =i\alpha jQ_n^{-3}+O(Q_n^{-4}).
\end{equation}
Indeed $Q_{n+j}=Q_n+j\pi/R$, and the coefficient of $Q_n^{-2}$
in that expansion is $-ib/(2\tau^3)$.
Put $\rho_\ell=|z_\ell|$, $d_\ell=(\rho_\ell-R)/c_0$ and
$S=\sum_{\ell=1}^M\rho_\ell^{-2}$. Proposition~\ref{prop:cb-radial-coupling} gives the exact factorization
\[
 \kappa_{n\ell}=\eta_n\rho_\ell^{-1}e^{-\lambda_nd_\ell},
 \qquad
 |\eta_n|\sim a_0Q_n^{-4},\quad
 a_0=\frac{b}{2\tau^3\sqrt{2\pi R}}.
\]
In particular,
$\|\kappa_n\|=|\eta_n|c_n$, where
$c_n^2=\sum_\ell\rho_\ell^{-2}e^{-2\operatorname{Re}\lambda_nd_\ell}
\longrightarrow S$.

\noindent After the unitary time reversal $s=T-t$, introduce the entire
$L^2(0,T)^M$-valued function
\[
 f(\zeta)_\ell(s)=\rho_\ell^{-1}e^{\zeta(s-d_\ell)},
 \qquad 1\le\ell\le M.
\]
The physical representing functions are
$\overline{\eta_{n+j}}f(\overline{\lambda_{n+j}})$; for normalized
amplitudes their scalar factors have modulus $c_{n+j}^{-1}$.
Set $\varepsilon_n=Q_n^{-3}$ and
$\mu_{n,j}=(\overline{\lambda_{n+j}}-\overline{\lambda_n})/
\varepsilon_n$. By \eqref{eq:cb-radial-neighbour-spacing},
$\mu_{n,j}\to-i\alpha j$.

\noindent For $0\le k\le J$ let $D_{n,k}$ be the divided difference of $f$
at $\overline{\lambda_n},\ldots,\overline{\lambda_{n+k}}$.
The integral formula for divided differences gives
\[
 D_{n,k}\longrightarrow
 \frac{f^{(k)}(-i/\tau)}{k!}\quad\hbox{in }L^2(0,T)^M.
\]
These limiting vectors are linearly independent: in any one component a linear combination is a nonvanishing exponential times a polynomial in $s-d_\ell$. Thus the synthesis map $B_n$ with columns $D_{n,k}$ is uniformly bounded above and below on $\C^{J+1}$. Newton interpolation gives the exact factorization
\[
 \big[f(\overline{\lambda_n}),\ldots,
             f(\overline{\lambda_{n+J}})\big]
 =B_n\operatorname{diag}(1,\varepsilon_n,\ldots,
                      \varepsilon_n^J)V_n,
\]
where
\[
 (V_n)_{kj}=\prod_{\ell=0}^{k-1}
                   (\mu_{n,j}-\mu_{n,\ell})\quad(k\le j),
 \qquad (V_n)_{kj}=0\quad(k>j).
\]
The matrices $V_n$ converge to an invertible triangular matrix because the limits $-i\alpha j$ are distinct. The singular values of this synthesis map are therefore comparable, in decreasing order, to $1,\varepsilon_n,\ldots,\varepsilon_n^J$.
Multiplication of its columns by unit phases preserves singular values. The remaining column moduli converge to $S^{-1/2}$ for the normalized map, and are uniformly asymptotic to $a_0Q_n^{-4}$ for the physical map. Squaring gives \eqref{eq:cb-radial-gram-scales}. Finally, the largest minimum control norm equals the reciprocal of the smallest singular value, by \eqref{eq:cb-optimal}, proving
\eqref{eq:cb-radial-sharp-cost}.
\end{proof}

\noindent Since $\mathcal T_n=\gamma_n^{-1}\asymp Q_n^4$, the worst-case
cost of prescribing $J+1$ consecutive physical residues grows like
$\mathcal T_n^{1+3J/4}$.

\subsection{Persistence of the pressure}\label{sec:cb-persistence}
\begin{theorem}[Free extinction and persistence of the interior pressure]
\label{thm:cb-persistence}
\noindent Let $q\in L^2(0,T)^M$ be extended by zero outside $(0,T)$.
\begin{enumerate}[label=\textup{(\roman*)},leftmargin=2.2em]
\item If $b=0$, then in every bounded observation region $D$ the free
pressure $P^0(T+s)|_D$ vanishes for
$s>c_0^{-1}\max_j\sup_{x\in D}|x-z_j|$.
\item Let $b>0$. If $r_p(q)\ne0$ at a simple pole $\lambda_p$ of width
$\gamma_p=-\operatorname{Re}\lambda_p$, the total interior pressure satisfies
no exponential bound of the form  $\|P(T+s)\|_{L^2(\Omega)}\le C e^{-\delta s}$ for all sufficiently
large $s$ at any rate $\delta>\gamma_p$. A nonzero radial residue at a
pole simple in the radial subspace of a ball gives the same conclusion.
\item Let $b>0$, $\Omega=B_R$, and $\rho_j=|z_j|$. If
\[
 g_q(t):=\sum_{j=1}^M\rho_j^{-1}q_j(t-\rho_j/c_0)\not\equiv0,
\]
then all sufficiently high members of the accumulating radial family have
nonzero residue. The interior pressure is nonzero at arbitrarily late times
and satisfies no exponential decay bound of any positive rate. For one
exterior source the condition is exactly $q_1\not\equiv0$.
\end{enumerate}
\end{theorem}
\begin{proof}
\noindent \textup{(i)} For $x\in D$ and $s$ above the stated threshold, each retarded
time $T+s-|x-z_j|/c_0$ exceeds $T$. Every term of \eqref{eq:inc} vanishes.

\noindent \textup{(ii)} An exponential bound at rate $\delta$ would make the
$L^2(\Omega)$-valued future Laplace transform holomorphic on
$\operatorname{Re}\lambda>-\delta$. Its integral over any finite interval
is entire, and its tail converges locally uniformly there. If
$\delta>\gamma_p$, this half-plane contains $\lambda_p$, contradicting the
nonzero residue in \eqref{eq:cb-future} by uniqueness of continuation.
An orthogonal radial projection preserves the assumed bound, so the same
argument applies to a radial residue.

\noindent \textup{(iii)} The radial poles $\lambda_n$ of Proposition~\ref{prop:radial}
are simple in their sector, $\lambda_n\to i/\tau$ and $\gamma_n\to0$.
Their exterior modes are $U_n(x)=C_ne^{-\lambda_n|x|/c_0}/|x|$, with
$C_n\ne0$ by radial Cauchy uniqueness. By
\eqref{eq:cb-future} and \eqref{eq:cb-reciprocity},
\[
 r_n(q)=-\frac{C_ne^{\lambda_n T}}{a(\lambda_n)d_n}\,
 \widehat g_q(\lambda_n),\qquad
 \widehat g_q(\lambda)=\int_\R e^{-\lambda t}g_q(t)\dd t .
\]
Compact support makes $\widehat g_q$ entire, and Fourier uniqueness makes
it nonzero as a function when $g_q\not\equiv0$. Its zeros cannot accumulate
at $i/\tau$. Thus $r_n(q)\ne0$ for all large $n$. Given $\delta>0$,
choose such an $n$ with $\gamma_n<\delta$ and apply \textup{(ii)}.
Eventual extinction would imply an exponential bound at every rate.
For $M=1$, $g_q$ is a nonzero scalar multiple of a translate of $q_1$.
\end{proof}
\noindent With several sources the delayed histories may cancel in $g_q$.
In that case the radial argument alone gives no conclusion about the other
angular components.

\section{Comparison with the non-dispersive model}
\label{sec:nondispersive-comparison}
\noindent We compare the terminal maps, the outgoing poles and the local pressure remaining after a finite-duration excitation.
\subsection{Vanishing coupling}\label{sec:vanishing}
\noindent We write $\Lc_{T,b}^P$ for the acoustic terminal map to display its dependence on $b$, with $\Lc_{T,0}^P=\Lc_T^0$.
Setting $b=0$ in \eqref{eq:aug} gives the free point-source
wave equation in a homogeneous background studied in \cite{ASfree}, after normalization of the background
coefficients and source amplitudes. If the auxiliary equation for $u$ is retained at $b=0$, it is passively driven and has no acoustic feedback; its contribution to \eqref{eq:energy} vanishes.

\begin{proposition}
\label{prop:nondispersive-limit}
\noindent Fix $T>0$, $b_*>0$, $c_0,\tau$, $\Omega$ and the source array.
There is $C_T>0$, independent of $b\in[0,b_*]$, such that
\begin{equation}\label{eq:nondispersive-limit}
 \| (\Lc_{T,b}^P-\Lc_{T,0}^P)q\|_{H^1(\R^3)\times L^2(\R^3)}
 \le C_T b\|q\|_{L^2(0,T)^M}.
\end{equation}
If $\gamma_{T,0}>0$ is a lower bound for $\Lc_{T,0}^P$ from
Proposition~\ref{prop:free}, then, enlarging $C_T$ if necessary,
\begin{equation}\label{eq:nondispersive-coercivity}
 \|\Lc_{T,b}^Pq\|_{\X^P}
 \ge (\gamma_{T,0}-C_Tb)\|q\|_{L^2(0,T)^M}.
\end{equation}
Thus the acoustic terminal map is injective with closed range and a uniformly bounded inverse on its range for all sufficiently small $b$.
\end{proposition}

\begin{proof}
\noindent The bounded perturbation construction for \eqref{eq:W} is uniform for $0\le b\le b_*$ in the fixed, unweighted space $\Hc$. Together with Lemma~\ref{lem:inc}, it gives
$\sup_{0\le t\le T}(\|P_b(t)\|_{L^2}+\|u_b(t)\|_{L^2(\Omega)})
\le C_T\|q\|_{L^2(0,T)^M}$.
The difference $W_b=P_b-P_\inc$ has zero Cauchy data and satisfies
\[
 c_0^{-2}\partial_t^2W_b-\Delta W_b
 =-\frac b{\tau^2}\1_\Omega(P_b-u_b).
\]
The wave estimate for an $L^1(0,T;L^2)$ forcing proves
\eqref{eq:nondispersive-limit}; the triangle inequality and free coercivity give \eqref{eq:nondispersive-coercivity}.
\end{proof}

\noindent
For $q\in L^2(0,T)^M$ and $b\ge0$ we have
\[
 \Lc_{T,b}^Pq\in H^1(\R^3)\times L^2(\R^3)
 \quad\Longleftrightarrow\quad q\in H_0^1(0,T)^M .
\]
Indeed, $P(T)$ is already in $L^2$, and the scattered pair has finite
energy by \eqref{eq:nondispersive-limit}. It suffices to treat the incident
field. If $q\in H_0^1(0,T)^M$, each profile $f_j$ of \eqref{eq:outgoing}
belongs to $H_0^1(0,c_0T)$. After extension by zero, $f'_j$ and $f_j/r$
belong to $L^2(0,\infty)$ by Hardy's inequality. Radial integration in
\eqref{eq:outgoing} gives the claimed regularity, as in \cite{ASfree}.

\noindent Conversely, let $g=P_\inc(T)\in H^1(\R^3)$. For each $j$ the function
$M_jg(r)=r\int_{\mathbb S^2}g(z_j+r\theta)\dd\theta$ belongs to
$H_0^1(0,\infty)$. Indeed, for smooth compactly supported $g$ the trace
at zero vanishes and Cauchy--Schwarz in the angular variables gives
\[
 \|M_jg\|_2\le\sqrt{4\pi}\|g\|_2,\qquad
 \|(M_jg)'\|_2\le\sqrt{4\pi}\big(\|g/r_j\|_2+\|\nabla g\|_2\big).
\]
Hardy's inequality and density give the assertion. With $d_{ij}=|z_i-z_j|$,
integration in the polar angle about the line of centers gives
\[
 M_jg(r)=f_j(r)+\sum_{i\ne j}\frac1{2d_{ij}}
             \int_{|r-d_{ij}|}^{r+d_{ij}} f_i(\rho)\dd\rho .
\]
Each integral vanishes at zero and has compact support. Its derivative
$f_i(r+d_{ij})-\operatorname{sgn}(r-d_{ij})f_i(|r-d_{ij}|)$ is in $L^2$,
even for an $L^2$ history. Thus $f_j\in H_0^1(0,\infty)$ and its trace at $c_0T$ also
vanishes because $f_j=0$ beyond that radius. This gives
$q_j\in H_0^1(0,T)$ for every $j$.
\subsection{Resonances for nonzero coupling}
\noindent The outgoing pencil is $F_b(\lambda)=I+b\lambda^2(1+\tau^2\lambda^2)^{-1}N_\lambda$.
At $b=0$ it extends as $F_0\equiv I$, so the material singularities are removable and there are no inclusion-induced scattering poles. For every $b>0$, when the exterior is connected, Theorem~\ref{thm:body} instead gives infinitely many poles accumulating at $\pm i/\tau$. For a fixed algebraically simple nonzero eigenvalue $\mu$ of $N_{i/\tau}$, Theorem~\ref{thm:smallcoupling} gives
\[
 \lambda_\mu(b)=\frac i\tau-\frac{ib}{2\tau^3}\mu+O(b^2),
 \qquad b\downarrow0.
\]
\noindent For $M+1$ fixed distinct algebraically simple nonzero eigenvalues of $N_{i/\tau}$ whose branches remain accessible for all sufficiently small positive $b$, \eqref{eq:cb-smallcoupling-cost} with $J=1$ gives
unit normalized residue targets with minimum control norm at least $c_Tb^{-1}$. Thus the worst-case cost of prescribing normalized residues diverges as $b\downarrow0$, although the acoustic terminal map remains bounded below
uniformly at fixed $T$ by \eqref{eq:nondispersive-coercivity}.
\subsection{Local pressure after excitation}\label{sec:free-persistence}
\noindent For $b=0$, the retarded formula \eqref{eq:inc} gives, in every bounded observation region $D$,
\begin{equation}\label{eq:free-extinction}
 P^0(T+s)|_D=0\quad\text{for }s>d_D,\qquad
 d_D=\frac1{c_0}\max_j\sup_{x\in D}|x-z_j|.
\end{equation}
\noindent At a fixed time $T$, Proposition~\ref{prop:nondispersive-limit} says
that the acoustic terminal map differs from the free map by $O(b)$ and
remains bounded below for sufficiently small $b$. Thus the acoustic state at
$T$ determines the source history stably in both regimes. After $T$, their local pressures evolve differently. For $b=0$, the pressure vanishes in $D$ after the travel time in \eqref{eq:free-extinction}. For a ball with $b>0$, every nonzero history at one exterior source gives a pressure in the ball that is nonzero at arbitrarily late times (Theorem~\ref{thm:cb-persistence}). Its size at any particular late time may be small.

\begingroup
\noindent Prescribing $r_p(q)=1$ fixes the contribution \eqref{eq:cb-temporal-contribution} of
the pole $\lambda_p$. The other contributions may interfere with it. We now choose
$q$ so that the \emph{total} pressure in $\Omega$ follows this mode. We allow $T$ to vary
and stop the sources before $T-d_\Omega$. By \eqref{eq:free-extinction}, the same
sources give $P^0(T+s)|_\Omega=0$ for all $s\ge0$.

\begin{theorem}[Generation of a resonant mode]\label{thm:cb-preparation}
\noindent Let $\lambda_p$ be an accessible pole satisfying \eqref{eq:cb-simple} and
$\|\phi_p\|_{L^2(\Omega)}=1$. For every $S>0$ and $\varepsilon>0$, there exist
$T>d_\Omega$ and a complex control $q\in C_c^\infty(0,T-d_\Omega)^M$ such that
$r_p(q)=1$ and
\begin{equation}\label{eq:cb-prepared-pressure}
 \sup_{0\le s\le S}\big\|P(T+s)|_\Omega-e^{\lambda_p s}\phi_p\big\|_{L^2(\Omega)}
 <\varepsilon .
\end{equation}
\end{theorem}
\begin{proof}
\noindent Fix $T_0>d_\Omega$. By \eqref{eq:cb-coupling} and $\kappa_p\ne0$, choose
$q^0\in C_c^\infty(0,T_0-d_\Omega)^M$ with $e^{\lambda_p T_0}A_p(q^0)=1$.
With $P_{q^0}$ the corresponding pressure, set $v(s)=P_{q^0}(T_0+s)|_\Omega$.
Then $\operatorname*{Res}_{\lambda=\lambda_p}\widehat v(\lambda)=\phi_p$ by \eqref{eq:cb-future}.

\noindent Let $\mathcal M_S$ be the closed linear span in
$C([0,S];L^2(\Omega))\times\C$ of the pairs
\[
 \big(v(t+\cdot),e^{\lambda_p t}\big),\qquad t\ge0.
\]
We show that $(e^{\lambda_p\cdot}\phi_p,1)\in\mathcal M_S$.
For $\operatorname{Re}\lambda>0$, the Laplace transform in $t$ of the above pair
belongs to $\mathcal M_S$ by \eqref{eq:reachable-growth}. Its components are
\[
 \int_0^\infty e^{-\lambda t}v(t+s)\dd t
 =e^{\lambda s}\left(\widehat v(\lambda)-
      \int_0^s e^{-\lambda r}v(r)\dd r\right),\qquad
 \frac{1}{\lambda-\lambda_p}.
\]
Since $0\le s\le S$, the integral from $0$ to $s$ is entire in $\lambda$ with
values in $C([0,S];L^2(\Omega))$. By \eqref{eq:cb-terminal-LS}, the transform
extends meromorphically to $\mathcal D_\tau$ and its residue at $\lambda_p$ is
$(e^{\lambda_p\cdot}\phi_p,1)$. Every continuous linear functional vanishing on
$\mathcal M_S$ vanishes on this transform for $\operatorname{Re}\lambda>0$ and,
by continuation, on its residue. The assertion follows by Hahn--Banach.

\noindent We can therefore approximate $(e^{\lambda_p\cdot}\phi_p,1)$ by finite sums
$\sum_\ell c_\ell(v(t_\ell+\cdot),e^{\lambda_p t_\ell})$, $t_\ell\ge0$.
The second component tends to one. Dividing by it for all sufficiently large indices, we can
assume that $\sum_\ell c_\ell e^{\lambda_p t_\ell}=1$.
Choose such a sum with error less than $\varepsilon$ in the first component. Put
\[
 t_* = \max_\ell t_\ell,\qquad T=T_0+t_*,\qquad
 q(t)=\sum_\ell c_\ell q^0(t-t_*+t_\ell),
\]
where $q^0$ is extended by zero. Then $q\in C_c^\infty(0,T-d_\Omega)^M$.
By time translation and \eqref{eq:cb-future},
\[
 P(T+s)|_\Omega=\sum_\ell c_\ell v(t_\ell+s),\qquad
 r_p(q)=\sum_\ell c_\ell e^{\lambda_p t_\ell}=1.\qedhere
\]
\end{proof}

\noindent Taking $S=1/\gamma_p$, where $\gamma_p=-\operatorname{Re}\lambda_p$, we obtain
\begin{equation}\label{eq:cb-prepared-lifetime}
 \|P(T+s)\|_{L^2(\Omega)}\ge e^{-\gamma_p s}-\varepsilon
 \ge e^{-1}-\varepsilon,\qquad 0\le s\le 1/\gamma_p.
\end{equation}
This bound is for the complex pressure. For $\operatorname{Re}q$,
\eqref{eq:cb-prepared-pressure} holds for the real parts.

\noindent For $\Omega=B_R$, apply the proof to the radial projection. By Propositions~\ref{prop:radial}
and~\ref{prop:cb-radial-coupling}, a single exterior source gives \eqref{eq:cb-prepared-pressure}
for this projection with $S=\mathcal T_n=1/\gamma_n\asymp n^4$ for all large $n$.
By orthogonality, \eqref{eq:cb-prepared-lifetime} holds for the full pressure even if
$\lambda_n^{\rm rad}$ coincides with a nonradial pole.

\noindent \emph{Several modes.} For $K$ distinct accessible simple poles and $r\in\C^K$,
one can impose $r_p(q)=r_p$ and replace $e^{\lambda_p s}\phi_p$ in
\eqref{eq:cb-prepared-pressure} by $\sum_{p=1}^K r_p e^{\lambda_p s}\phi_p$.
For each $p$ choose $q^0$ with zero amplitudes at the other $K-1$ poles.
This follows from Theorem~\ref{thm:cb-finite} on $(0,T_0-d_\Omega)$ and density,
as the moment map has finite-dimensional range. Translations preserve these zeros.
Delay the resulting controls to a common $T$ and add them with weights $r_p$,
taking the individual errors smaller than $\varepsilon/(1+\sum_p|r_p|)$.

\noindent \emph{Cost of generating one mode.} As $q$ vanishes after $T-d_\Omega$,
Cauchy--Schwarz in \eqref{eq:cb-future} gives, for $r_p(q)=1$,
\begin{equation}\label{eq:cb-preparation-cost}
 \|q\|_{L^2(0,T)^M}^2\ge
 \frac{2\gamma_p}{\|\kappa_p\|^2
 (e^{-2\gamma_p d_\Omega}-e^{-2\gamma_p T})}.
\end{equation}
For a radial mode in a ball, \eqref{eq:ball-width} and \eqref{eq:cb-radial-coupling-size}
give $\|q\|_{L^2(0,T)^M}\ge c n^2$ uniformly in $T>d_\Omega$ and
$\|q\|_{L^2(0,T)^M}\ge c_T n^4$ for fixed $T>d_\Omega$.
These bounds use only the unit residue and the support of $q$.
\par
\endgroup

\renewcommand{\bibliofont}{\fontsize{8.7}{10}\selectfont}

\end{document}